\documentclass[11pt,a4paper]{article}
\usepackage[margin=2.5cm]{geometry}
\usepackage[T1]{fontenc}
\usepackage{lmodern}
\usepackage{amsthm}
\usepackage{epstopdf}
\usepackage[caption=false]{subfig}
\usepackage{url}
\usepackage[numbers,sort&compress]{natbib}

\theoremstyle{plain}
\newtheorem{theorem}{Theorem}[section]
\newtheorem{lemma}[theorem]{Lemma}
\newtheorem{corollary}[theorem]{Corollary}

\theoremstyle{definition}
\newtheorem{definition}[theorem]{Definition}

\theoremstyle{remark}
\newtheorem{remark}[theorem]{Remark}

\usepackage{amsmath,amssymb,amsfonts}
\usepackage{enumitem}
\usepackage{algorithm}
\usepackage{algpseudocode}
\usepackage{graphicx}
\usepackage{xcolor}
\usepackage{booktabs}
\usepackage{float}
\usepackage[hidelinks]{hyperref}

\newcommand{\R}{\mathbb{R}}
\newcommand{\N}{\mathbb{N}}
\newcommand{\inner}[2]{\left\langle #1,#2\right\rangle}
\newcommand{\norm}[1]{\left\lVert #1\right\rVert}
\newcommand{\abs}[1]{\left\lvert #1\right\rvert}
\newcommand{\Clarke}{\partial^{\circ}}
\newcommand{\pred}{\operatorname{pred}}
\newcommand{\ared}{\operatorname{ared}}
\DeclareMathOperator{\conv}{conv}

\theoremstyle{definition}
\newtheorem{assumption}{Assumption}

\begin{document}

\title{A Trust-Region Algorithm for Bilevel Optimization
Problems Constrained by Quasi-Variational Inequalities}

\author{Zakarya Dardour$^{1}$, Rachid El Idrissi$^{2}$,\\
El Mostafa Kalmoun$^{3}$\thanks{Corresponding author: E.Kalmoun@aui.ma} and Lahoussine Lafhim$^{1}$\\[0.7em]
\small $^{1}$Laboratoire L2MASI, Faculty of Sciences Dhar El Mahraz,\\
\small Sidi Mohammed Ben Abdellah University, Fez, Morocco\\
\small $^{2}$Multidisciplinary Laboratory of Research and Innovation (LPRI),\\
\small Moroccan School of Engineering Sciences (EMSI), Casablanca 20250, Morocco\\
\small $^{3}$Al Akhawayn University in Ifrane, Ifrane, Morocco}
\date{}

\maketitle

\begin{abstract}
This paper considers a bilevel optimization problem constrained by a quasi-variational inequality. The problem is reformulated through the optimal value function of a lower-level parametric problem, and under partial calmness a local solution also locally minimizes a nonsmooth penalized objective. When the lower-level constraints are affine in the lower-level variable, we propose a trust-region algorithm whose piecewise linear model keeps every nearly optimal vertex piece of the value function. The idealized algorithm either stops at a stationary point of the penalized problem or generates a sequence whose criticality measure has lower limit zero and which has a stationary accumulation point. The analysis covers value functions that are neither smooth nor convex, a case that existing trust-region methods for the value function reformulation leave open. On 33 bilevel instances with a generalized Nash equilibrium lower level, the method reaches the reference global value from most starting points for a suitable penalty parameter, whereas a trust-region method based on a single subgradient of the value function stalls at its kinks.
\end{abstract}

\par\medskip

\par\medskip

\section{Introduction}
\label{sec:intro}

Variational inequalities, introduced by Stampacchia~\cite{Sta1964for} in 1964, are used to model equilibrium problems in economics, transportation, mechanics and game theory. Work on bilevel problems with variational inequality constraints includes~\cite{Wan2013onb, Out1994ono, Ye1997nec, Ye2000con, Hua2014sev}; see also the references therein.

A closely related setting is \emph{bilevel optimization}, in which the feasible set of an upper-level problem is implicitly constrained by the solution set of a lower-level problem. The conceptual foundations trace back to Von Stackelberg~\cite{Sta1952the}, while the first rigorous mathematical formulation is due to Bracken and McGill~\cite{Bra1973mat}. Bilevel problems arise in hierarchical decision-making in engineering design, economic equilibrium, transportation, and machine learning;
see~\cite{Ben1988age, Dem2002fou} for surveys and
references therein.

In this paper, we consider an \emph{optimization problem constrained by a quasi-variational inequality} (OPQVI):
\begin{equation}\tag{OPQVI}\label{OPQVI}
    \min_{x,\,y}\; F(x,y) \qquad
    \text{subject to} \quad G(x,y) \leq 0,\quad y \in S(x),
\end{equation}
where $F: \R^{n} \times \R^{m} \to \R$ is the leader objective function, $G: \R^{n} \times \R^{m} \to \R^{p}$ is the constraint function of the upper-level problem, and $S:\R^{n}\rightrightarrows \R^{m}$ is the solution mapping of the following quasi-variational inequality (QVI):
\begin{equation}\tag{QVI}\label{QVI}
    \text{Find } y \in Y(x,y) \text{ such that }
    \inner{f_{0}(x,y)}{\xi - y} \geq 0 \quad \forall\,\xi \in Y(x,y),
\end{equation}
where $f_{0}: \R^{n} \times \R^{m} \to \R^{m}$, and the parametric feasible set is 
$$Y(x,y) = \{\xi \in \R^{m} : g_{0}(x,y,\xi) \leq 0\},$$
where $g_{0}: \R^{n} \times \R^{m} \times \R^{m} \to \R^{q}$ is the constraint function of the lower-level problem. Throughout, $F$, $G$, $f_0$ and $g_0$ are continuously differentiable.

The solution mapping $S$ and the feasible set $\mathcal{F}$ of~\eqref{OPQVI}
are:
\begin{align}
    S(x) &:= \bigl\{y \in Y(x,y) :
    \inner{f_{0}(x,y)}{\xi - y} \geq 0,\;
    \forall\,\xi \in Y(x,y)\bigr\},\label{solution-map}\\
    \mathcal{F} &:= \bigl\{(x,y)\in \R^{n}\times\R^{m} :
    G(x,y)\leq 0,\; y\in S(x)\bigr\},\label{feasible-set-OPQVI}
\end{align}

Problem~\eqref{OPQVI} belongs to the class of generalized bilevel programs with variational inequality constraints~\cite{Ye1999opt, Ye2000con, RachidJNVA, RachidRairo, Dardour}.

\medskip
Standard reformulation strategies for~\eqref{OPQVI} include the Karush-Kuhn-Tucker (KKT) approach~\cite{che1995the}, which replaces the lower-level QVI by its optimality conditions. This replacement is equivalent to~\eqref{OPQVI} only under convexity and a constraint qualification, and even then local solutions may fail to correspond~\cite{dem2010sec}. In this paper, we adopt the \emph{optimal value function reformulation}, which needs neither assumption. For the QVI, the constraint $f-V\leq0$ is the gap function constraint of Auslender~\cite{Aus1976optim}, since $f(x,y)-V(x,y)$ equals the gap function $\sup_{\xi\in Y(x,y)}\inner{f_0(x,y)}{y-\xi}$. Writing it through the value function of the auxiliary problem lets us use the tools developed for bilevel programs, namely partial calmness and the Clarke subdifferential of $V$.
Standard constraint qualifications fail for this reformulation~\cite{Ye1997exa}. Under the \emph{partial calmness} condition of Ye and Zhu~\cite{ye1995optimality}, a local solution of the resulting single-level problem is also a local solution of a penalized problem with a nonsmooth objective. For the algorithm, we restrict the lower-level constraints to be affine in the lower-level variable and build \emph{trust-region} models from the nearly optimal vertex pieces of the value function. The full details of this reformulation are presented in Section~\ref{sec:prelim}.

\medskip
The value function approach was pioneered by Ye and
Zhu~\cite{ye1995optimality}. First- and second-order optimality conditions have been studied
in~\cite{Ye1999opt,Ye2000con} and~\cite{DardourCarpathian,MehlitzZemkoho21,Liu2025}, respectively. Mordukhovich and Outrata~\cite{MordukhovichOutrata2007} derived first-order necessary optimality conditions for programs with QVI constraints through a generalized equation reformulation.

Trust-region methods for constrained nonsmooth optimization are treated in~\cite{conn2000trust, vardi1985trust, calamai1987projected, more1988trust}. Numerical methods for standard bilevel programs built on the value function reformulation include a smoothing projected gradient method~\cite{LinXuYe2014}. Methods built on its partial calmness penalization include semismooth Newton~\cite{FischerZemkohoZhou2022}, Gauss--Newton~\cite{FliegeTinZemkoho2021} and Levenberg--Marquardt~\cite{TinZemkoho2023} schemes. In all these works, the lower-level feasible set depends only on the upper-level variable.

\medskip
The work closest to ours is the thesis of Murray~\cite{Murray2022}, which applies a trust-region method to the exact penalization of the value function reformulation of a standard bilevel program. At each iterate, the value function is replaced by its linearization along a single subgradient, computed from one lower-level solution and its multipliers. Murray proves convergence in two cases. If the lower-level problem is convex in the lower-level variable, with affine equality constraints, and satisfies the linear independence constraint qualification (LICQ) and the second-order sufficient condition at every iterate, the value function is continuously differentiable there, and the method reduces to a classical trust-region method for smooth problems~\cite[Theorem~3.3.1]{Murray2022}. If the lower-level problem is fully convex, the value function is convex, so the penalized objective is upper-$C^1$, and the bundle trust-region theory of Apkarian, Noll and Ravanbod~\cite{ApkarianNollRavanbod2016} applies to the linear model~\cite[Theorem~3.3.4]{Murray2022}. Outside these two cases, Murray observes that the choice of the subgradient may be crucial for convergence, and Murray suggests enriching the generalized gradient, for instance by a bundle approach, as future work~\cite[p.~41]{Murray2022}.

The class~\eqref{OPQVI} includes problems outside both cases, even when the data are simple. If the lower-level constraints are affine in the lower-level variable and satisfy LICQ, and $Y(x,y)$ is bounded, the value function $V$ is locally the minimum of finitely many smooth pieces, one for each vertex of $Y(x,y)$ (Lemma~\ref{lem:vertex-structure}). In general, $V$ is then neither smooth nor convex. Since $-V$ is the maximum of smooth functions, the penalized objective $F+\kappa(f-V)$ is lower-$C^1$, and at an actual kink of $V$ it is not upper-$C^1$, which is the property used in Murray's application of~\cite{ApkarianNollRavanbod2016} \cite[Theorem~3.3.4]{Murray2022}. At a kink of $V$, a model built on one subgradient is not first-order accurate in every direction (Remark~\ref{rem:subgrad}), and a trust-region method based on it can stall there. Section~\ref{sec:numerics} shows that this happens in practice: with our radius update and stopping test, a single-piece model succeeds in none of the tested runs on instances whose solution lies on a kink of $V$, and most of these runs stall until the iteration limit, while the multi-piece model proposed here reaches a stationary point in about 90 percent of them.

In this paper, we take up the case that Murray's analysis leaves open, for lower-level feasible sets $Y(x,y)$ that also depend on the lower-level variable $y$. The main contributions are as follows.
First, we reformulate problem~\eqref{OPQVI} as an equivalent single-level problem through the optimal value function, without imposing any constraint qualification or convexity assumption on the lower-level feasible set, and we recall that, under partial calmness at a local solution, this solution also locally minimizes the penalized problem~\eqref{OPQVI-Pkappa} for a sufficiently large penalty parameter. Second, for lower-level constraints that are affine in the lower-level variable, we give the Clarke subdifferential of $V$ exactly (Corollary~\ref{cor:clarke-V-exact}) and build a piecewise linear model that keeps every nearly optimal vertex piece of $V$ (Algorithm~\ref{alg:TR-bilevel}). This model is a concrete form of the enriched generalized gradient suggested in~\cite{Murray2022}. Third, Theorem~\ref{thm:convergence} shows that the idealized algorithm either stops at a stationary point of~\eqref{OPQVI-Pkappa} or generates a sequence with a stationary accumulation point. The penalized objective is the sum of a smooth function and the maximum of finitely many smooth functions, and our proof follows the trust-region theory for such composite problems due to Fletcher~\cite{fletcher1982model} and Yuan~\cite{yuan1985conditions}. Two points are specific to our setting: the model may keep only a truncated family $\mathcal{A}_k$ of pieces, which changes with the iterate, and the omitted pieces must then have a gap of at least a fixed $\varepsilon_V>0$ for the model error to be uniformly $o(\norm{s})$ (Remarks~\ref{rem:J-constant} and~\ref{rem:epsV}). Finally, we test the method on the example and on 33 bilevel instances whose lower level is a generalized Nash equilibrium problem with shared constraints, among them Harker's game~\cite{Harker1991} and the river basin model of Krawczyk and Uryasev~\cite{KrawczykUryasev2000}, and we compare it with Murray's method and with a single-piece variant of our algorithm.

\medskip
Section~\ref{sec:prelim} collects the background on trust-region methods, the value function reformulation, constraint qualifications,
properties of $V$, and partial calmness. Section~\ref{sec:TR-algorithm} presents the trust-region algorithm. Section~\ref{sec:convergence} is devoted to the convergence analysis. Section~\ref{sec:numerics} reports the numerical experiments, first on an example with an explicit value function and then on the test set. Section~\ref{sec:conclusion} concludes.

\section{Problem set-up and preliminaries}
\label{sec:prelim}

\subsection{Problem statement and value function reformulation} \label{subsec:VF}

We now present the problem~\eqref{OPQVI} formally and describe its single-level reformulation via the optimal value function.

Recall the solution mapping \(S\) and the feasible set \(\mathcal F\) defined in the Introduction.

The quasi-variational inequality \(\eqref{QVI}\) is equivalent to the following parametric optimization problem:
\begin{equation}\tag{$\mathcal{P}[x,y]$}\label{Auxiliary-Problem}
    \min_{\xi \in Y(x,y)} \;\inner{\xi}{f_{0}(x,y)},
\end{equation}
in the sense that $y \in S(x)$ if and only if $y \in Y(x,y)$ and $y$
solves~\eqref{Auxiliary-Problem}.

\begin{definition} \label{def:value-function}
    The optimal value function $V : \R^{n} \times \R^{m} \to \R \cup
    \{\infty\}$ of~\eqref{Auxiliary-Problem} is:
    \begin{equation}\label{value-function}
        V(x,y) := \inf_{\xi \in Y(x,y)} \inner{\xi}{f_{0}(x,y)},
    \end{equation}
    with $V(x,y) = +\infty$ when $Y(x,y) = \emptyset$.
\end{definition}

Setting $f(x,y) := \inner{y}{f_0(x,y)}$ and $g(x,y) := g_0(x,y,y)$,
the solution mapping satisfies:
\begin{equation}\label{value-function-reformulation}
    S(x) = \bigl\{y \in Y(x,y) : f(x,y) - V(x,y) \leq 0\bigr\},
\end{equation}
since $f(x,y) - V(x,y) \geq 0$ whenever $y\in Y(x,y)$, by definition of the infimum.
Using the latter expression of $S(x)$, \eqref{OPQVI} yields the single-level reformulation:
\begin{equation}\tag{OPQVI-R}\label{OPQVI-R}
    \min_{x,y}\; F(x,y) \quad
    \text{s.t.} \quad G(x,y) \leq 0,\quad
    g(x,y) \leq 0,\quad f(x,y) - V(x,y) \leq 0.
\end{equation}
The feasible sets of~\eqref{OPQVI} and~\eqref{OPQVI-R} coincide.

\begin{remark}
    If $Y(x,y)$ is convex for each $(x,y)$, the QVI is equivalent to a generalized equation with the convex normal cone~\cite{MordukhovichOutrata2007}. For related work on generalized equations and constraint qualifications, see~\cite{Gfrerer2017,Gfrerer2020}. The KKT reformulation~\cite{che1995the} requires convexity and a constraint qualification.
    The value function reformulation~\eqref{OPQVI-R} avoids all these requirements.
\end{remark}

Since our analysis is based on the lower-level optimal value function reformulation, it is convenient to recall some fundamental properties of the value function $V$.

First, for fixed $(x,y)$, the Lagrangian function of~\eqref{Auxiliary-Problem} is:
\begin{equation}\label{Lagrangian}
    \mathcal{L}(x,y,\xi,w)
    := \inner{\xi}{f_{0}(x,y)} + \inner{w}{g_{0}(x,y,\xi)},
    \quad w \in \R^{q}_+.
\end{equation}
The active index set and solution set are:
\begin{equation}\label{eq:active-set}
    I_{g_0}(x,y,\xi) := \{j : g_{0j}(x,y,\xi) = 0\},
    \qquad
    S_0(x,y) := \arg\min_{\xi \in Y(x,y)}\inner{\xi}{f_0(x,y)}.
\end{equation}

\begin{definition}\label{def:MFCQ-lower}
    The Mangasarian-Fromovitz constraint qualification (MFCQ) holds for~\eqref{Auxiliary-Problem} at $(x,y,\xi)$ if
    $\exists\, d \in \R^{m}$: $\nabla_\xi g_{0j}(x,y,\xi)^\top d < 0$
    for all $j \in I_{g_0}(x,y,\xi)$.
\end{definition}

\begin{definition}\label{def:LICQ-lower}
    LICQ holds at $(x,y,\xi)$ if $\{\nabla_\xi g_{0j}(x,y,\xi) :
    j \in I_{g_0}(x,y,\xi)\}$ is linearly independent.
\end{definition}

\begin{remark}
LICQ implies MFCQ. At a local minimizer of \eqref{Auxiliary-Problem}, MFCQ guarantees that the KKT multiplier set is nonempty, compact and convex. Under LICQ, this multiplier set is a singleton.
\end{remark}

The KKT multiplier set at a stationary point $\xi$ of~\eqref{Auxiliary-Problem}
is:
\begin{equation}\label{multiplier-set}
    \Lambda(x,y,\xi) := \bigl\{w \in \R^{q}_+ :
    \nabla_\xi \mathcal{L}(x,y,\xi,w) = 0,\;
    w^\top g_{0}(x,y,\xi) = 0\bigr\}.
\end{equation}

\begin{theorem}[{\cite[Theorem~4.14]{Dem2002fou}}]
\label{thm:lipschitz}
Suppose that $Y(x_0,y_0)$ is nonempty and that the feasible-set mapping $Y$ is locally bounded around $(x_0,y_0)$.
If MFCQ holds at $(x_0,y_0,\xi)$ for every $\xi\in S_0(x_0,y_0)$, then $V$ is locally Lipschitz continuous around $(x_0,y_0)$.
\end{theorem}

Since $V$ is locally Lipschitz, we use the Clarke subdifferential. For a locally Lipschitz $\phi : \R^N \to \R$, the Clarke directional derivative and subdifferential are:
\begin{align}
    \phi^{\circ}(x_0; r) &:=
    \limsup_{\substack{x \to x_0 \\ t \downarrow 0}}
    \frac{\phi(x+tr)-\phi(x)}{t}, \nonumber\\
    \Clarke\phi(x_0) &:= \{\zeta \in \mathbb{R}^{N} :
    \phi^{\circ}(x_0;d) \geq \inner{\zeta}{d},\;\forall d\}.
\end{align}

\begin{theorem}[{Adapted from \cite[Theorems~3.38 and~3.57, Corollary~4.35]{Mordukhovich2006}}]
\label{thm:subdifferential}
    Under the assumptions of Theorem~\ref{thm:lipschitz}:
    \begin{equation}
        \Clarke V(x_0, y_0) \subseteq
        \conv \bigcup_{\xi \in S_0(x_0,y_0)}\;
        \bigcup_{w \in \Lambda(x_0,y_0,\xi)}
        \nabla_{(x,y)} \mathcal{L}(x_0, y_0, \xi, w).
    \end{equation}
\end{theorem}

\begin{corollary}\label{cor:LICQ-subdiff}
Under the assumptions of Theorem~\ref{thm:lipschitz}, suppose that $S_0(x_0,y_0)=\{\bar{\xi}\}$ and that LICQ holds at $(x_0,y_0,\bar{\xi})$.
Then $\Clarke V(x_0,y_0)=\{\nabla_{(x,y)}\mathcal{L}(x_0,y_0,\bar{\xi},\bar{w})\}$, where $\bar{w}$ is the unique KKT multiplier.
\end{corollary}

Standard constraint qualifications fail for~\eqref{OPQVI-R} at any feasible point~\cite[Proposition~1.1]{Ye1997exa}. We use the following alternative regularity condition.

\begin{definition}[\cite{ye1995optimality}]\label{def:partial-calmness}
    Problem~\eqref{OPQVI-R} is \emph{partially calm} at $(\bar{x}, \bar{y})$ if $\exists\, \kappa > 0$ and a neighbourhood $\mathcal{U}$ of $(0, \bar{x}, \bar{y})$ such that:
    $F(x,y) - F(\bar{x}, \bar{y}) + \kappa\abs{\theta} \geq 0$
    for all $(\theta, x, y) \in \mathcal{U}$ with $G(x,y) \leq 0$,
    $g(x,y) \leq 0$, $f(x,y) - V(x,y) + \theta = 0$.
\end{definition}

\begin{remark}
    Since $f(x,y)-V(x,y) \geq 0$ whenever $g(x,y)\leq 0$, the perturbation $\theta$ satisfying $f(x,y)-V(x,y)+\theta=0$ must satisfy $\theta \leq 0$. Partial calmness quantifies stability of optimal solutions with respect to downward perturbations of the value function constraint. Sufficient conditions include local error bound conditions and calmness in the sense of Clarke~\cite{ye1995optimality}.
\end{remark}

\begin{theorem}[{\cite[Proposition~3.3]{ye1995optimality}}]\label{thm:exact-penalty}
    Let $(\bar{x}, \bar{y})$ be a local solution of~\eqref{OPQVI-R}.
    Then~\eqref{OPQVI-R} is partially calm at $(\bar{x}, \bar{y})$ if and only if $\exists\, \kappa > 0$ such that $(\bar{x}, \bar{y})$
    is a local solution of:
    \begin{equation}\tag{OPQVI-P$_\kappa$}\label{OPQVI-Pkappa}
        \min_{x,y}\; \underbrace{F(x,y) +
        \kappa(f(x,y) - V(x,y))}_{=:\;P_\kappa(x,y)} \quad
        \text{s.t.} \quad G(x,y) \leq 0,\; g(x,y) \leq 0.
    \end{equation}
\end{theorem}
The proof in~\cite{ye1995optimality} concerns a value function of $x$ only, but it uses only $f-V\geq0$ on $\{G\leq0,\ g\leq0\}$ and applies without change; see also~\cite{Ye1997exa}.

\begin{remark} \label{rem:calm-TR}
    Theorem~\ref{thm:exact-penalty} is the basis of our approach. Under partial calmness, the nonsmooth bilevel constraint $f-V\leq 0$ is absorbed into the objective at the cost of a scalar $\kappa > 0$. This gives~\eqref{OPQVI-Pkappa} with only the explicit constraints $G \leq 0$ and $g \leq 0$, which is exactly the inequality-constrained structure of Section~\ref{subsec:TR}. The nonsmoothness of $V$ is the remaining difficulty, addressed in Section~\ref{sec:TR-algorithm}.
\end{remark}

\subsection{Trust-region methods}
\label{subsec:TR}

Trust-region methods are among the standard frameworks of nonlinear optimization. Their origin lies in the work of Levenberg~\cite{levenberg1944method} and Marquardt~\cite{marquardt1963algorithm}, and Conn, Gould and Toint~\cite{conn2000trust} give a thorough analysis. Unlike line search methods, which first fix a descent direction and then select a step length, a trust-region method determines direction and length together by minimizing a local model within a ball of controlled radius. This keeps the iteration well behaved on nonconvex and ill-conditioned problems.

\subsubsection*{The unconstrained setting}

Consider
\begin{equation}\tag{UP}\label{eq:unconstrained}
   \min_{x} \; f(x) \ : \ x\in \mathbb{R}^{n},
\end{equation}
where $f : \R^n \to \R$ is twice continuously differentiable and bounded below. In this subsection only, $f$, $g$ and $\mathcal{X}$ denote the data of a generic problem, not the functions and sets of~\eqref{OPQVI}. At iteration $k$, $f$ is approximated near $x^k$ by the quadratic model
\begin{equation}\label{eq:model}
    m_k(x^k + d) := f(x^k) + \nabla f(x^k)^\top d
    + \frac{1}{2}\, d^\top B_k\, d,
\end{equation}
where $d \in \R^n$ is the trial step and $B_k$ is a symmetric matrix, typically an approximation of $\nabla^2 f(x^k)$ when $f$ is twice differentiable. The trial step approximately minimizes~\eqref{eq:model} over the \emph{trust-region ball} of radius $\Delta_k > 0$:
\begin{equation}\tag{TRS}\label{eq:TRS}
    \min_{d \in \R^n} \; m_k(x^k + d)
    \quad \text{subject to} \quad \norm{d} \leq \Delta_k.
\end{equation}
Problem~\eqref{eq:TRS} need not be solved exactly; standard solvers are the secular equation approach~\cite{more1983computing} and the Steihaug--Toint truncated conjugate gradient method~\cite{steihaug1983conjugate, toint1981towards}. It suffices that $d^k$ satisfies the \emph{Cauchy decrease condition}
\begin{equation}\label{eq:Cauchy}
    m_k(x^k) - m_k(x^k + d^k) \geq
    \kappa_{\mathrm{fcd}}\norm{\nabla f(x^k)}
    \min\!\left\{\Delta_k,\,
    \frac{\norm{\nabla f(x^k)}}{\max\{\norm{B_k},1\}}
    \right\},\qquad \kappa_{\mathrm{fcd}}\in(0,1),
\end{equation}
which holds, for a suitable $\kappa_{\mathrm{fcd}}$, at the Cauchy point (the minimizer of the model along the steepest descent direction within the ball).

The quality of $d^k$ is measured by the \emph{agreement ratio}~\cite[Section~6.3]{conn2000trust}
\begin{equation}\label{eq:rho}
\rho_k := \dfrac{R_k}{\pred_k},
\end{equation}
where $R_k := f(x^k) - f(x^k + d^k)$ is the actual decrease of the objective function and $\pred_k := m_k(x^k) - m_k(x^k + d^k)$ is the decrease predicted by the model. A value $\rho_k \approx 1$ indicates that the model predicts $f$ accurately, and a small or negative value signals a poor prediction. With parameters $0 < \eta_1 \leq \eta_2 < 1$ and $0 < \gamma_1 < 1 < \gamma_2$, the acceptance test and the radius update are given in Table~\ref{Table1}; typical values are $\eta_1 = 0.1$, $\eta_2 = 0.75$, $\gamma_1 = 0.5$ and $\gamma_2 = 2$~\cite{conn2000trust}. The method iterates until $\norm{\nabla f(x^k)}\leq\varepsilon$; see~\cite[Algorithm~6.1.1]{conn2000trust} and~\cite[Chapter~4]{nocedal2006numerical}.

\begin{table}[htbp]
\centering
\small
\caption{Trust-region acceptance test and radius update.} \label{Table1}
\setlength{\tabcolsep}{4pt}
\begin{tabular}{@{}lll@{}}
\toprule
Ratio & Step & Radius \\
\midrule
$\rho_k < \eta_1$ & rejected: $x^{k+1} = x^k$ & $\Delta_{k+1} \in [\gamma_1\norm{d^k}, \gamma_1\Delta_k]$ \\
$\eta_1 \leq \rho_k < \eta_2$ & accepted: $x^{k+1} = x^k + d^k$ & $\Delta_{k+1} = \Delta_k$ \\
$\rho_k \geq \eta_2$ & accepted: $x^{k+1} = x^k + d^k$ & $\Delta_{k+1} \in [\Delta_k, \gamma_2\Delta_k]$ if $\norm{d^k} = \Delta_k$, else $\Delta_{k+1} = \Delta_k$ \\
\bottomrule
\end{tabular}
\end{table}

\begin{theorem}[{\cite[Theorem~6.4.5]{conn2000trust}}]
\label{thm:global_conv}
Consider the optimization problem~\eqref{eq:unconstrained}.
Assume that $f$ is bounded below and twice continuously
differentiable with bounded Hessian,
$\norm{B_k}\leq\kappa_B$ for all $k$, and
\eqref{eq:Cauchy} holds at every iteration.
Suppose further that the standard trust-region
acceptance and radius-update rules are satisfied.
Then, ${\displaystyle\liminf_{k\to\infty}}\norm{\nabla f(x^k)}=0$.
\end{theorem}

\begin{remark}[Local convergence]
Under additional regularity assumptions, trust-region Newton methods may achieve superlinear or quadratic local convergence. In particular, if $f$ is twice continuously differentiable, $B_k=\nabla^2 f(x^k)$, the iterates converge to a stationary point $x^*$ at which $\nabla^2 f(x^*)$ is positive definite, and the trial steps eventually coincide with the Newton steps and are accepted, then the convergence is superlinear.
Moreover, if the Hessian is Lipschitz continuous in a neighbourhood of $x^*$, the convergence is quadratic; see~\cite{nocedal2006numerical}.
\end{remark}

\subsubsection*{Inequality-constrained problems}

We now consider problems with inequality constraints,
\begin{equation}\label{eq:ICP}
    \min_{x \in \R^n} \; f(x)
    \quad \text{subject to} \quad g(x) \leq 0,
\end{equation}
where $g : \R^n \to \R^p$ is continuously differentiable. This is the relevant setting for the penalized problem arising from~\eqref{OPQVI}, whose constraints are all of inequality type. The feasible set is $\mathcal{X} := \{x : g(x) \leq 0\}$.

Assume that $\mathcal{X}$ is nonempty, compact,
and convex. At iteration $k$, the trial step is
computed by approximately solving the following
trust-region subproblem:

\begin{equation}\label{eq:TRS-ineq}
    \min_{d\in\R^n}\;m_k(x^k+d)
    \quad\text{subject to}\quad
    \norm{d}\leq\Delta_k,\quad
    x^k+d\in\mathcal{X}.
\end{equation}
We define the following criticality measure:
\begin{equation}\label{eq:criticality-smooth}
    \psi(x):=
    \max_{\substack{x+d\in\mathcal{X}\\
                   \norm{d}\leq 1}}
    \left\{-\nabla f(x)^\top d\right\}.
\end{equation}

\begin{theorem}[Adapted from {\cite[Theorem~12.2.2 and Section~12.2.2]{conn2000trust}}]
\label{thm:global_conv_ineq}
Assume that $\mathcal{X}$ is nonempty, compact,
and convex, that $f$ is continuously differentiable
with Lipschitz-continuous gradient on $\mathcal{X}$,
and that $\norm{B_k}\leq\kappa_B$ for all $k$.
Suppose that the trial steps satisfy
\eqref{eq:TRS-ineq} and the sufficient decrease
condition
\[
m_k(x^k)-m_k(x^k+d^k)
\geq
\kappa_{\mathrm{fcd}}\psi(x^k)
\min\left\{
\Delta_k,1,
\frac{\psi(x^k)}{\max\{\norm{B_k},1\}}
\right\},
\]
where $\kappa_{\mathrm{fcd}}\in(0,1)$, and that
the standard trust-region acceptance and
radius-update rules are satisfied. Then,
\[
\liminf_{k\to\infty}\psi(x^k)=0.
\]
Consequently, at least one accumulation point
of the sequence is stationary for~\eqref{eq:ICP}
and satisfies the KKT conditions provided that
MFCQ holds at that point.
\end{theorem}

\begin{remark}
The acceptance test and the radius update of
Algorithm~\ref{alg:TR-bilevel} in
Section~\ref{sec:TR-algorithm} follow the classical
trust-region framework described above.
The main difference is that the model is built
for the nonsmooth penalized objective $P_\kappa$
and keeps the nearly optimal vertex pieces of $V$.
As in~\eqref{eq:TRS-ineq}, the original constraints
are imposed directly in the trust-region subproblem. Feasibility of the iterates is therefore maintained.
\end{remark}

\section{Trust-region algorithm for \eqref{OPQVI}}
\label{sec:TR-algorithm}

We develop the trust-region algorithm for~\eqref{OPQVI} via the
penalized problem~\eqref{OPQVI-Pkappa}. The penalized objective:
\begin{equation}\label{eq:penalty-obj}
    P_\kappa(x,y) := F(x,y) + \kappa\bigl(f(x,y) - V(x,y)\bigr)
\end{equation}
plays the role of the true objective function throughout this section.
It combines the upper-level objective $F$ with a penalty term $\kappa
(f - V)$ that is nonnegative and equals zero exactly when $y \in S(x)$.
Since $V$ is nonsmooth, $P_\kappa$ is nonsmooth, which prevents direct
application of the method of Section~\ref{subsec:TR}. A single Clarke subgradient of $V$ yields an affine model that is wrong to first order on at least one side of each kink of $V$, and solutions may occur where optimal pieces of $V$ have distinct gradients, that is, exactly at such kinks (this happens in the example of Section~\ref{sec:numerics}). We therefore exploit the structure of $V$: for the class of lower-level problems considered below, $V$ is locally the minimum of finitely many smooth functions, and the model keeps every nearly active piece instead of a single linearization.

\subsection{Structure of the value function}
\label{subsec:linearization}
From now on, $\mathcal{X}$ denotes the feasible set of~\eqref{OPQVI-Pkappa},
$\mathcal{X} := \{(x,y) :G(x,y) \leq 0,\; g(x,y) \leq 0\}.$

From now on we assume that the lower-level constraints are affine in $\xi$:
\begin{equation}\label{eq:affine-LL}
    g_0(x,y,\xi) = A(x,y)\,\xi - b(x,y),
\end{equation}
where $A:\R^n\times\R^m\to\R^{q\times m}$ and $b:\R^n\times\R^m\to\R^q$ are continuously differentiable. Throughout this section, $F$, $f_0$ and $G$ are also continuously differentiable (as in Assumption~\ref{ass:standing}\ref{A1}), and the expression~\eqref{Lagrangian} defining $\mathcal{L}$ is used for all $w\in\R^q$, not only $w\geq0$. Write $z:=(x,y)$. Then $Y(z)=\{\xi\in\R^m : A(z)\xi\leq b(z)\}$ is a polyhedron whose description depends on $z$, and, since the objective $\inner{\xi}{f_0(z)}$ of~\eqref{Auxiliary-Problem} is linear in $\xi$, problem~\eqref{Auxiliary-Problem} is a linear program. The example of Section~\ref{sec:numerics} belongs to this class.

For an index set $J\subseteq\{1,\ldots,q\}$ with $|J|=m$, let $A_J(z)$ and $b_J(z)$ denote the rows of $A(z)$ and $b(z)$ indexed by $J$. Whenever $A_J(z)$ is nonsingular, we set
\begin{equation}\label{eq:vertex-pieces}
    \xi_J(z) := A_J(z)^{-1}b_J(z),\qquad
    \phi_J(z) := \inner{\xi_J(z)}{f_0(z)},
\end{equation}
and we let $w_J(z)\in\R^q$ be the vector with components $-\bigl(A_J(z)^{-\top}f_0(z)\bigr)_j$ for $j\in J$ and $0$ for $j\notin J$.

\begin{assumption}\label{ass:LL-polyhedral}
There are a neighbourhood $\mathcal{N}$ of $\mathcal{X}$ and a bounded set $\Xi\subset\R^m$ such that $\emptyset\neq Y(z)\subseteq\Xi$ for all $z\in\mathcal{N}$. Moreover, for every $\bar z\in\mathcal{X}$, LICQ holds for~\eqref{Auxiliary-Problem} at every $\xi\in Y(\bar z)$; that is, the rows $\{A_j(\bar z): j\in I_{g_0}(\bar z,\xi)\}$ are linearly independent.
\end{assumption}

For $\bar z\in\mathcal{X}$, let $\mathcal{J}(\bar z)$ denote the family of index sets $J$ such that $J=I_{g_0}(\bar z,\xi)$ for some vertex $\xi$ of $Y(\bar z)$.

\begin{lemma}[Local vertex structure]\label{lem:vertex-structure}
Let Assumption~\ref{ass:LL-polyhedral} hold and let $\bar z\in\mathcal{X}$. Then:
\begin{enumerate}[label=\textup{(\alph*)}]
    \item every $J\in\mathcal{J}(\bar z)$ satisfies $|J|=m$, $A_J(\bar z)$ is nonsingular, and the vertex with active set $J$ is $\xi_J(\bar z)$;
    \item there is a neighbourhood $N$ of $\bar z$ such that, for every $z\in N$ and $J\in\mathcal{J}(\bar z)$, the matrix $A_J(z)$ is nonsingular, and the vertices of $Y(z)$ are exactly the points $\xi_J(z)$, $J\in\mathcal{J}(\bar z)$;
    \item on $N$, $V(z)={\displaystyle\min_{J\in\mathcal{J}(\bar z)}}\phi_J(z)$, each $\phi_J$ is continuously differentiable, and
    \begin{equation}\label{eq:piece-gradient}
        \nabla\phi_J(z)=\nabla_{(x,y)}\mathcal{L}\bigl(z,\xi_J(z),w_J(z)\bigr),
    \end{equation}
    where $\mathcal{L}$ is the Lagrangian~\eqref{Lagrangian}.
\end{enumerate}
\end{lemma}

\begin{proof}
\begin{itemize}
\item[(a)] At a vertex $\xi$ of $Y(\bar z)$ the active rows span $\R^m$. By Assumption~\ref{ass:LL-polyhedral} they are linearly independent, so exactly $m$ constraints are active, $A_J(\bar z)$ is nonsingular for $J=I_{g_0}(\bar z,\xi)$, and $\xi=\xi_J(\bar z)$.

\item[(b)] For $J\in\mathcal{J}(\bar z)$, continuity gives a neighbourhood on which $A_J(z)$ is nonsingular and $\xi_J$ is continuous. By (a), the constraints $j\notin J$ are strictly inactive at $\xi_J(\bar z)$; by continuity they remain strictly inactive at $\xi_J(z)$ for $z$ close to $\bar z$. Hence $\xi_J(z)\in Y(z)$, its active rows are those of the nonsingular matrix $A_J(z)$, and $\xi_J(z)$ is a vertex of $Y(z)$. Conversely, suppose that there are $z_k\to\bar z$ and vertices $\zeta_k$ of $Y(z_k)$ that are not of the form $\xi_J(z_k)$ with $J\in\mathcal{J}(\bar z)$. Each $\zeta_k$ has $m$ linearly independent active rows; since there are finitely many index sets, we may assume (after passing to a subsequence) that these rows are indexed by a fixed set $J$, so that $\zeta_k=\xi_J(z_k)$ and $J\notin\mathcal{J}(\bar z)$. As $\zeta_k\in\Xi$, a further subsequence converges to some $\bar\zeta$, and continuity gives $A(\bar z)\bar\zeta\leq b(\bar z)$ and $A_J(\bar z)\bar\zeta=b_J(\bar z)$. By LICQ at $\bar\zeta$, the $m$ rows $A_J(\bar z)$ are linearly independent, so $\bar\zeta$ is a vertex of $Y(\bar z)$ whose active set contains $J$; by (a) it equals $J$. Thus $J\in\mathcal{J}(\bar z)$, a contradiction.

\item[(c)] Shrink $N$ so that $N\subseteq\mathcal{N}$. For $z\in N$, $Y(z)$ is a nonempty bounded polyhedron, so the linear program~\eqref{Auxiliary-Problem} attains its minimum at a vertex, and (b) gives $V(z)={\displaystyle\min_{J\in\mathcal{J}(\bar z)}}\phi_J(z)$. Each $\phi_J$ is continuously differentiable because $A_J^{-1}$, $b_J$ and $f_0$ are. Since $A_J(z)\xi_J(z)=b_J(z)$ and $w_J(z)$ vanishes outside $J$, we have $\phi_J(z)=\mathcal{L}(z,\xi_J(z),w_J(z))$, and $\nabla_\xi\mathcal{L}(z,\xi_J(z),w_J(z))=f_0(z)+A_J(z)^\top (w_J(z))_J=0$ by the definition of $w_J$. The chain rule therefore gives~\eqref{eq:piece-gradient}: the term involving the derivative of $\xi_J$ is multiplied by $\nabla_\xi\mathcal{L}=0$, and the term involving the derivative of $w_J$ is multiplied by $(A(z)\xi_J(z)-b(z))_J=0$ on $J$ and vanishes off $J$.
\end{itemize}
\end{proof}

For $z\in\mathcal{X}$, let $\mathcal{A}(z):=\{J\in\mathcal{J}(z):\phi_J(z)=V(z)\}$ be the set of optimal vertices of~\eqref{Auxiliary-Problem}.

\begin{corollary}\label{cor:clarke-V-exact}
Under Assumption~\ref{ass:LL-polyhedral}, for every $z\in\mathcal{X}$ the function $-V$ is Clarke regular at $z$ and
\begin{equation}\label{eq:clarke-V-exact}
    \Clarke V(z)=\conv\bigl\{\nabla\phi_J(z): J\in\mathcal{A}(z)\bigr\}.
\end{equation}
Consequently, $P_\kappa$ is Clarke regular on $\mathcal{X}$ and $\Clarke P_\kappa(z)=\nabla F(z)+\kappa\nabla f(z)-\kappa\,\Clarke V(z)$.
\end{corollary}

\begin{proof}
By Lemma~\ref{lem:vertex-structure}(c) with $\bar z=z$, near $z$ the function $-V={\displaystyle\max_{J\in\mathcal{J}(z)}}(-\phi_J)$ is a pointwise maximum of finitely many continuously differentiable functions. Such a function is Clarke regular, and its Clarke subdifferential is the convex hull of the gradients of the active functions~\cite[Proposition~2.3.12]{Clarke1983}. Since $\Clarke(-V)=-\Clarke V$, this gives~\eqref{eq:clarke-V-exact}. The statement on $P_\kappa$ follows because $F$ and $f$ are continuously differentiable.
\end{proof}

\begin{remark}\label{rem:subgrad}
For $J\in\mathcal{A}(z)$, LICQ implies that $w_J(z)$ is the unique KKT multiplier of~\eqref{Auxiliary-Problem} at $\xi_J(z)$, so $w_J(z)\geq0$, and $\nabla\phi_J(z)$ is one of the Lagrangian gradients that appear in the upper estimate of Theorem~\ref{thm:subdifferential}. By Corollary~\ref{cor:clarke-V-exact}, every such vertex gradient is a Clarke subgradient of $V$, and $\Clarke V(z)$ is exactly their convex hull, so no selection problem arises. A single one of them, however, may describe $V$ only on one side of a kink: if the optimal-vertex gradients $\nabla\phi_J(z)$, $J\in\mathcal{A}(z)$, are not all equal, then $V$ is not differentiable at $z$, and no affine model of $V$ is first-order accurate in every direction. The model below therefore uses all nearly optimal vertices.
\end{remark}

\subsection{Model construction}
\label{subsec:models}

Fix a tolerance $\varepsilon_V>0$, write $z_k:=(x_k,y_k)$ and $s:=z-z_k$, and let
\begin{equation}\label{eq:eps-active}
    \mathcal{A}^{\varepsilon_V}(z_k):=\bigl\{J\in\mathcal{J}(z_k):\ \phi_J(z_k)\leq V(z_k)+\varepsilon_V\bigr\}
\end{equation}
be the set of $\varepsilon_V$-optimal vertices of~\eqref{Auxiliary-Problem} at $z_k$. The model uses a set $\mathcal{A}_k$, determined by $z_k$, with
\[
    \mathcal{A}^{\varepsilon_V}(z_k)\subseteq\mathcal{A}_k\subseteq\mathcal{J}(z_k).
\]
The basic choice is $\mathcal{A}_k=\mathcal{A}^{\varepsilon_V}(z_k)$. A larger set is convenient when $Y(z)$ is a product of polytopes, as in Section~\ref{sec:numerics}: there one may keep, for each factor, the vertices whose value is within $\varepsilon_V$ of the minimum of that factor, and the product of these sets contains $\mathcal{A}^{\varepsilon_V}(z_k)$. All results below hold for any such $\mathcal{A}_k$, because their proofs use only that $\mathcal{A}_k$ contains every $\varepsilon_V$-optimal vertex and consists of vertices of $Y(z_k)$. The set $\mathcal{A}_k$ contains $\mathcal{A}(z_k)$, so it is nonempty. We model $V$ by the minimum of the linearizations of these pieces,
\begin{equation}\label{VF-approximation}
    \widetilde{V}_k(z) := \min_{J\in\mathcal{A}_k}\Bigl(\phi_J(z_k)+\inner{\nabla\phi_J(z_k)}{s}\Bigr),
\end{equation}
where $\nabla\phi_J(z_k)$ is given by~\eqref{eq:piece-gradient}. Since every $\phi_J(z_k)$ with $J\in\mathcal{A}_k$ is at least $V(z_k)$, with equality for $J\in\mathcal{A}(z_k)$, we have $\widetilde{V}_k(z_k)=V(z_k)$. The local model of $P_\kappa$ is
\begin{equation}\label{model-Pk}
    \mathcal{M}_k(z)
    := F(z_k)+\inner{\nabla F(z_k)}{s}+\tfrac12 s^\top B_k^F s
    +\kappa\Bigl(f(z_k)+\inner{\nabla f(z_k)}{s}+\tfrac12 s^\top B_k^f s-\widetilde{V}_k(z)\Bigr),
\end{equation}
so that $\mathcal{M}_k(z_k)=P_\kappa(z_k)$. We write $B_k:=B_k^F+\kappa B_k^f$. The method of this paper uses the piecewise linear model $B_k^F=B_k^f=0$, which is the sum of a linear function and the convex piecewise linear function $-\kappa\widetilde V_k$ and requires only gradients of $F$, $f$ and of the pieces $\phi_J$. The analysis of Section~\ref{sec:convergence} also allows symmetric matrices $B_k^F$, $B_k^f$ with bounded norms (Assumption~\ref{ass:standing}\ref{A4}), so curvature information may be added to the model, but we do not use it in our experiments. The term $-\kappa\widetilde V_k$ keeps all $\varepsilon_V$-optimal pieces of $V$, so the model follows $V$ on each side of a kink. Pieces with $\phi_J(z_k)>V(z_k)+\varepsilon_V$ are omitted; by continuity they do not affect $V$ in a neighbourhood of $z_k$ whose size depends on $\varepsilon_V$.

\subsection{The trust-region subproblem}
\label{subsec:TR-subproblem}

At iteration $k$, the trial point $(\bar{x}_k, \bar{y}_k)$ solves:
\begin{equation}\label{TR-subproblem}
    \min_{(x,y)} \;\mathcal{M}_k(x,y)
    \quad \text{s.t.} \quad
    \norm{(x,y) - (x_k, y_k)} \leq \Delta_k, \;
    G(x,y) \leq 0, \;
    g(x,y) \leq 0.
\end{equation}

\medskip
\noindent\textbf{Feasibility.}
Recall that $\mathcal{X}$ is the feasible set of~\eqref{OPQVI-Pkappa}.
The constraints $G \leq 0$ and $g\leq 0$ appear directly in~\eqref{TR-subproblem}, so every solution $(\bar{x}_k, \bar{y}_k)$ satisfies both constraints exactly. Feasibility with respect to $G$ and $g$ is therefore maintained at every iteration without a restoration phase, unlike in methods that penalize these constraints. Since $(x_k, y_k) \in
\mathcal{X}$ at every iteration and $s = 0$ is always admissible, problem~\eqref{TR-subproblem} is always feasible.

\medskip
\noindent\textbf{Epigraph form.} With an auxiliary variable $\tau\in\R$, problem~\eqref{TR-subproblem} is equivalent to
\begin{equation}\label{eq:TR-epigraph}
\begin{aligned}
    \min_{s,\tau}\ \ & \inner{\nabla F(z_k)+\kappa\nabla f(z_k)}{s}+\tfrac12 s^\top B_k s+\kappa\tau\\
    \text{s.t.}\ \ & \tau\geq-\phi_J(z_k)-\inner{\nabla\phi_J(z_k)}{s}\quad (J\in\mathcal{A}_k),\qquad
    \norm{s}\leq\Delta_k,\qquad z_k+s\in\mathcal{X},
\end{aligned}
\end{equation}
up to the constant $F(z_k)+\kappa f(z_k)$. For the $\ell_\infty$-norm and polyhedral $\mathcal{X}$, this is a linear program when $B_k=0$ and a quadratic program, possibly nonconvex, otherwise. The number of additional linear constraints equals $|\mathcal{A}_k|$.

\medskip
\noindent\textbf{Criticality measure.} Let $\mathcal{M}_k^{1}$ denote the model~\eqref{model-Pk} with $B_k^F=B_k^f=0$, and define
\begin{equation}\label{eq:criticality}
    \chi_k:=\mathcal{M}_k(z_k)-\min\bigl\{\mathcal{M}_k^{1}(z_k+s):\ \norm{s}\leq1,\ z_k+s\in\mathcal{X}\bigr\}\ \geq 0.
\end{equation}
The function $s\mapsto\mathcal{M}^{1}_k(z_k+s)$ is convex. Hence, when $\mathcal{X}$ is convex, $\chi_k=0$ if and only if $s=0$ minimizes it over $\mathcal{X}-z_k$, that is,
\[
    0\in\nabla F(z_k)+\kappa\nabla f(z_k)-\kappa\conv\bigl\{\nabla\phi_J(z_k):J\in\mathcal{A}(z_k)\bigr\}+N_{\mathcal{X}}(z_k),
\]
because only the pieces with $\phi_J(z_k)=V(z_k)$ are active at $s=0$. By Corollary~\ref{cor:clarke-V-exact} this is the condition $0\in\Clarke P_\kappa(z_k)+N_{\mathcal{X}}(z_k)$, which, since $P_\kappa$ is Clarke regular, means that $P_\kappa$ has no feasible first-order descent direction at $z_k$. Thus $\chi_k$ measures stationarity for~\eqref{OPQVI-Pkappa} with the whole Clarke subdifferential of $V$, not with one selected element.

\medskip
\noindent\textbf{Sufficient model decrease.} We do not require~\eqref{TR-subproblem} to be solved exactly. We require the trial step $s_k:=\bar z_k-z_k$ to satisfy
\begin{equation}\label{eq:Cauchy-constrained}
    \mathcal{M}_k(z_k)-\mathcal{M}_k(\bar z_k)
    \geq\kappa_{\mathrm{fcd}}\,\chi_k
    \min\Bigl\{\Delta_k,\,1,\,\frac{\chi_k}{\max\{\beta_k,1\}}\Bigr\},
    \qquad
    \beta_k:=\max_{\norm{d}\leq1}\abs{d^\top B_k d},
\end{equation}
where $\norm{\cdot}$ is the norm used in the trust region (any computable upper bound on $\beta_k$ may replace it). When $\mathcal{X}$ is convex, this condition can always be met for every $\kappa_{\mathrm{fcd}}\in(0,\tfrac12]$. Indeed, $\mathcal{X}$ is closed, so some $s^1$ attains the minimum in~\eqref{eq:criticality}; let $t:=\min\{\Delta_k,1,\frac{\chi_k}{\max\{\beta_k,1\}}\}$. Then $z_k+ts^1\in\mathcal{X}$ and $\norm{ts^1}\leq\Delta_k$. Convexity of $\mathcal{M}^{1}_k(z_k+\cdot)$ gives $\mathcal{M}^{1}_k(z_k+ts^1)\leq\mathcal{M}_k(z_k)-t\chi_k$, and therefore
\[
    \mathcal{M}_k(z_k)-\mathcal{M}_k(z_k+ts^1)\geq t\chi_k-\tfrac12t^2\beta_k\geq\tfrac12t\chi_k,
\]
since $t\beta_k\leq\chi_k$. Measures of this type are standard for trust-region methods applied to composite nonsmooth functions~\cite{fletcher1982model,yuan1985conditions}.

\begin{remark}\label{rem:feasibility-sub}
Since the constraints $G(x,y)\leq 0$ and $g(x,y)\leq 0$ are imposed explicitly in~\eqref{TR-subproblem}, every feasible solution of the trust-region subproblem satisfies the constraints of the penalized problem.
Moreover, since $(x_k,y_k)\in\mathcal{X}$, the current iterate is feasible for the subproblem. Consequently, the trust-region subproblem is always feasible, and feasibility is preserved at every accepted iteration, provided that the subproblem constraints are enforced exactly.
\end{remark}

\subsection{Acceptance criterion and radius update}
\label{subsec:acceptance}

The quality of the trial step is measured by comparing the actual reduction in $P_\kappa$, the true penalized objective of~\eqref{OPQVI-Pkappa}, with the predicted reduction from the model
$\mathcal{M}_k$:
\begin{equation}\label{eq:rho-constrained}
    \rho_k := \frac{\ared_k}{\pred_k}, \quad
    \ared_k := P_\kappa(x_k, y_k) - P_\kappa(\bar{x}_k, \bar{y}_k),
    \quad
    \pred_k := \mathcal{M}_k(x_k, y_k) -
    \mathcal{M}_k(\bar{x}_k, \bar{y}_k).
\end{equation}
Evaluating $\ared_k$ requires $V(\bar{x}_k, \bar{y}_k)$, which is obtained by solving~\eqref{Auxiliary-Problem} at the trial point: $V(\bar{x}_k, \bar{y}_k) = \inner{\bar{\xi}_k^*}{f_0(\bar{x}_k, \bar{y}_k)}$ where $\bar{\xi}_k^* \in S_0(\bar{x}_k,\bar{y}_k)$ is a global minimizer. Condition~\eqref{eq:Cauchy-constrained}
ensures $\pred_k \geq 0$.

The iterate and radius are updated with $0 < \nu_1 \leq \nu_2 < 1$ (analogous to $\eta_1, \eta_2$ in Table~\ref{Table1}) and
$0 < \sigma_1 < 1 < \sigma_2$ (analogous to $\gamma_1, \gamma_2$):
\begin{equation}\label{eq:radius-update}
\Delta_{k+1}:=
\begin{cases}
\min\{\sigma_2\Delta_k,\Delta_{\max}\},
& \text{if } \rho_k\geq\nu_2
\text{ and } \|s_k\|=\Delta_k,\\[1mm]
\sigma_1\Delta_k,
& \text{if } \rho_k<\nu_1,\\[1mm]
\Delta_k,
& \text{otherwise}.
\end{cases}
\end{equation}

\subsection{Complete algorithm}
\label{subsec:complete-algo}

\begin{algorithm}[H]
\caption{Trust-region method for \eqref{OPQVI} via partial calmness}
\label{alg:TR-bilevel}
\begin{algorithmic}[1]
    \Require Feasible $(x_0,y_0)\in\mathcal{X}$; $\Delta_0,\Delta_{\max},
             \Delta_{\min}>0$ with $\Delta_0\leq\Delta_{\max}$; $\kappa>0$; $\varepsilon_V>0$; $0<\nu_1\leq\nu_2<1$;
             $0<\sigma_1<1<\sigma_2$; $\kappa_{\mathrm{fcd}}\in(0,\tfrac12]$;
             $\varepsilon_1,\varepsilon_2,\varepsilon_3>0$;
             $k_{\max}\in\N$.
    \Ensure A point $(x_k,y_k)\in\mathcal{X}$ and the criterion that stopped the run; if it is SC1, then $\chi_k\leq\varepsilon_1$.
    \State \textbf{Init.} Solve the linear program~\eqref{Auxiliary-Problem} at $z_0$; determine a set $\mathcal{A}_0\supseteq\mathcal{A}^{\varepsilon_V}(z_0)$ as in Section~\ref{subsec:models}, and $\phi_J(z_0)$, $\nabla\phi_J(z_0)$ for $J\in\mathcal{A}_0$ by~\eqref{eq:vertex-pieces}--\eqref{eq:piece-gradient}. Set $k\leftarrow 0$.
    \While{none of SC1--SC5 is satisfied}
        \State \textbf{Model.} Build $\mathcal{M}_k$ via~\eqref{model-Pk} using all pieces $J\in\mathcal{A}_k$.
        \State \textbf{Subproblem.} Compute $(\bar{x}_k,\bar{y}_k)$ solving~\eqref{TR-subproblem} (equivalently~\eqref{eq:TR-epigraph}) satisfying~\eqref{eq:Cauchy-constrained}.
        \State \textbf{Value function.} Solve~\eqref{Auxiliary-Problem} at $(\bar{x}_k,\bar{y}_k)$ and set $V(\bar z_k)$ to its optimal value.
        \State \textbf{Ratio.} Compute $\rho_k$ via~\eqref{eq:rho-constrained}.
        \If{$\rho_k\geq\nu_1$}
            \State $(x_{k+1},y_{k+1})\leftarrow(\bar{x}_k,\bar{y}_k)$
                   \Comment{Accept}
            \State Determine $\mathcal{A}_{k+1}$, $\phi_J(z_{k+1})$ and $\nabla\phi_J(z_{k+1})$ for $J\in\mathcal{A}_{k+1}$.
        \Else
            \State $(x_{k+1},y_{k+1})\leftarrow(x_k,y_k)$,\;
                   $\mathcal{A}_{k+1}\leftarrow\mathcal{A}_k$
                   \Comment{Reject}
        \EndIf
        \State \textbf{Update radius.} Set $\Delta_{k+1}$
               via~\eqref{eq:radius-update}.
        \State $k\leftarrow k+1$
    \EndWhile
    \State \Return $(x_k,y_k)$
\end{algorithmic}
\end{algorithm}

\subsection{Stopping criteria}
\label{subsec:stopping}

\noindent\textbf{SC1: approximate stationarity}
\cite[Section~12.1]{conn2000trust},
\cite[Chapter~12]{nocedal2006numerical},
\cite{calamai1987projected}:
\begin{equation}\label{SC1}
    \chi_k\leq\varepsilon_1,
\end{equation}
with $\chi_k$ defined in~\eqref{eq:criticality}. It is computed by solving one extra problem of the form~\eqref{eq:TR-epigraph} with $B_k=0$ and $\Delta_k=1$ (a linear program for the $\ell_\infty$-norm and polyhedral $\mathcal{X}$). Since $\chi_k$ uses all optimal vertices of the lower-level problem, it vanishes exactly at stationary points of~\eqref{OPQVI-Pkappa} when $\mathcal{X}$ is convex; a single subgradient of $V$ does not have this property.

\medskip
\noindent\textbf{SC2: iterate displacement}
\cite[Section~8.3]{conn2000trust}:
\begin{equation}\label{SC2}
    \norm{(x_{k+1},y_{k+1}) - (x_k,y_k)} \leq \varepsilon_2.
\end{equation}
This detects stagnation of the iterates. It can trigger prematurely on rejected steps (where the displacement is exactly zero); when it is enabled, it is therefore tested only on accepted steps.

\medskip
\noindent\textbf{SC3: objective stagnation}
\cite[Section~7.3]{conn2000trust}:
\begin{equation}\label{SC3}
    \frac{\abs{P_\kappa(x_{k+1},y_{k+1}) - P_\kappa(x_k,y_k)}}
         {1 + \abs{P_\kappa(x_k,y_k)}} \leq \varepsilon_3.
\end{equation}
The division by $1+\abs{P_\kappa}$ combines an absolute test near zero with a relative test for large objective values. Like SC2, SC3 holds trivially on a rejected step, so when it is enabled it is tested only on accepted steps. The value $P_\kappa(x_{k+1},y_{k+1})$ is already available from the value function step of Algorithm~\ref{alg:TR-bilevel}, so SC3 incurs no additional computational cost.

\medskip
\noindent\textbf{SC4: radius collapse.} The test is $\Delta_k \leq \Delta_{\min}$.
This records a small trust-region radius. By itself it neither certifies stationarity nor identifies the cause of the stagnation.

\medskip
\noindent\textbf{SC5: maximum iterations.} The test is $k \geq k_{\max}$. It ensures finite termination in all cases.

\begin{remark}\label{rem:SC}
    SC1 certifies approximate stationarity for~\eqref{OPQVI-Pkappa} through the measure $\chi_k$; it does not certify optimality. A run stopped by SC2, SC3, SC4 or SC5 alone carries no stationarity certificate. The algorithm should report which criterion stopped it.
\end{remark}

\section{Convergence analysis}
\label{sec:convergence}

Throughout this section, the trust-region norm $\norm{\cdot}$, the penalty parameter $\kappa>0$ and the tolerance $\varepsilon_V>0$ are fixed, $\norm{\cdot}_*$ denotes the dual norm, and $z_k=(x_k,y_k)$. We write $h:=F+\kappa f$ for the smooth part of $P_\kappa$, so that $P_\kappa=h-\kappa V$.

\begin{assumption}\label{ass:standing}
\begin{enumerate}[label=\textup{(A\arabic*)}]
    \item\label{A1} $F$, $f_0$ and $G$ are continuously differentiable on $\R^n\times\R^m$, and the lower-level constraints have the form~\eqref{eq:affine-LL} with continuously differentiable $A$ and $b$.
    \item\label{A2} $\mathcal{X}$ is nonempty, compact and convex.
    \item\label{A3} Assumption~\ref{ass:LL-polyhedral} holds.
    \item\label{A4} There is $\bar\beta\geq0$ such that $\beta_k\leq\bar\beta$ for all $k$, where $\beta_k$ is defined in~\eqref{eq:Cauchy-constrained}. For the piecewise linear model, $\beta_k=0$ and we set $\bar\beta:=0$.
\end{enumerate}
\end{assumption}

Convexity of $\mathcal{X}$ is used in three places: it guarantees that~\eqref{eq:Cauchy-constrained} can be met, it makes $\chi_k=0$ equivalent to stationarity, and it gives the lower semicontinuity in Lemma~\ref{lem:criticality}(b). In the example of Section~\ref{sec:numerics}, $\mathcal{X}=\{(x,y):0\leq x\leq2,\ y\geq0,\ \tfrac34y\leq1+\tfrac12x\}$ is a polytope, and Assumption~\ref{ass:standing} holds. Partial calmness is not part of the assumption: it plays no role in the convergence proof and enters only in the interpretation of the limit (Remark~\ref{rem:convergence-scope}).

We call $\bar z\in\mathcal{X}$ a \emph{stationary point} of~\eqref{OPQVI-Pkappa} if $0\in\Clarke P_\kappa(\bar z)+N_{\mathcal{X}}(\bar z)$. By Corollary~\ref{cor:clarke-V-exact}, this means
\[
    0\in\nabla h(\bar z)-\kappa\conv\bigl\{\nabla\phi_J(\bar z):J\in\mathcal{A}(\bar z)\bigr\}+N_{\mathcal{X}}(\bar z).
\]

\begin{lemma}[Uniform local structure]\label{lem:uniform-structure}
Under~\ref{A1}--\ref{A3}, there exist $r_0>0$, $L>0$ and a nondecreasing function $\omega_V:[0,2r_0]\to[0,\infty)$ with $\omega_V(t)\to0$ as $t\downarrow0$ such that, for every $z\in\mathcal{X}$:
\begin{enumerate}[label=\textup{(\alph*)}]
    \item $V(z+s)={\displaystyle\min_{J\in\mathcal{J}(z)}}\phi_J(z+s)$ whenever $\norm{s}\leq r_0$;
    \item every $\phi_J$, $J\in\mathcal{J}(z)$, is continuously differentiable on the closed ball $\bar B(z,r_0)$, with $\norm{\nabla\phi_J(u)}_*\leq L$ and $\norm{\nabla\phi_J(u)-\nabla\phi_J(u')}_*\leq\omega_V(\norm{u-u'})$ for all $u,u'\in\bar B(z,r_0)$;
    \item $\mathcal{J}(z')=\mathcal{J}(z)$ for every $z'\in\mathcal{X}$ with $\norm{z'-z}\leq r_0$.
\end{enumerate}
\end{lemma}

\begin{proof}
For $\bar z\in\mathcal{X}$, let $N(\bar z)$ be the neighbourhood given by Lemma~\ref{lem:vertex-structure}, shrunk so that $N(\bar z)\subseteq\mathcal{N}$. By part~(b) of that lemma and its proof, for $z'\in N(\bar z)$ and $J\in\mathcal{J}(\bar z)$ the vertex $\xi_J(z')$ of $Y(z')$ has active set exactly $J$; hence $\mathcal{J}(z')=\mathcal{J}(\bar z)$ for $z'\in N(\bar z)\cap\mathcal{X}$. Choose $\rho(\bar z)>0$ with $\bar B(\bar z,3\rho(\bar z))\subseteq N(\bar z)$. The open balls $B(\bar z,\rho(\bar z))$ cover the compact set $\mathcal{X}$, so finitely many of them, centred at $\bar z_1,\dots,\bar z_p$, suffice. Set $\rho_i:=\rho(\bar z_i)$ and $r_0:={\displaystyle\min_i}\rho_i$.

Let $z\in\mathcal{X}$ and choose $i$ with $\norm{z-\bar z_i}<\rho_i$. Then $\bar B(z,2r_0)\subseteq\bar B(\bar z_i,3\rho_i)\subseteq N(\bar z_i)$, and $\mathcal{J}(z)=\mathcal{J}(\bar z_i)$. Part~(c) follows, since every $z'\in\mathcal{X}$ with $\norm{z'-z}\leq r_0$ lies in $N(\bar z_i)$. Part~(a) is Lemma~\ref{lem:vertex-structure}(c) on $N(\bar z_i)$. For part~(b), the finitely many functions $\phi_J$ with $J\in\mathcal{J}(\bar z_i)$, $i=1,\dots,p$, are continuously differentiable on the compact balls $\bar B(\bar z_i,3\rho_i)$. Their gradients are therefore bounded there, by $L$ say, and uniformly continuous with a common nondecreasing modulus $\omega_V$.
\end{proof}

\begin{remark}\label{rem:J-constant}
By Lemma~\ref{lem:uniform-structure}(c), $z\mapsto\mathcal{J}(z)$ is locally constant on $\mathcal{X}$. Since $\mathcal{X}$ is convex, hence connected, there is one family $\mathcal{J}$ with $\mathcal{J}(z)=\mathcal{J}$ for all $z\in\mathcal{X}$, and $V=\min_{J\in\mathcal{J}}\phi_J$ on a neighbourhood of $\mathcal{X}$. With the admissible choice $\mathcal{A}_k=\mathcal{J}$, the penalized objective $P_\kappa=F+\kappa f+\kappa\max_{J\in\mathcal{J}}(-\phi_J)$ is of the composite type treated in~\cite{fletcher1982model,yuan1985conditions}, and Theorem~\ref{thm:convergence} is then an instance of that theory with convex constraints. The analysis also covers truncated families $\mathcal{A}_k$, which change with the iterate. Truncation matters when $Y(z)$ is not a product of simple polytopes and enumerating all its vertices is expensive.
\end{remark}

A model built on a single subgradient of $V$ is accurate only up to $O(\norm{s})$ near a kink (Remark~\ref{rem:epsV}). The next lemma gives the uniform $o(\norm{s})$ accuracy that the convergence proof needs; it is where the multi-piece model and the condition $\varepsilon_V>0$ are used.

\begin{lemma}[Uniform model accuracy]\label{lem:model-consistency}
Under Assumption~\ref{ass:standing}, there exist $r>0$ and a nondecreasing function $\omega:[0,r]\to[0,\infty)$ with $\omega(t)\to0$ as $t\downarrow0$, both independent of $k$, such that
\begin{equation}\label{eq:model-accuracy}
    \bigl|P_\kappa(z_k+s)-\mathcal{M}_k(z_k+s)\bigr|\leq\norm{s}\,\omega(\norm{s})
    \qquad\text{for all }k\text{ and all }\norm{s}\leq r,
\end{equation}
for every choice of $B_k$ allowed by~\ref{A4}. One may take $r:=\min\{r_0,\frac{\varepsilon_V}{2L}\}$ with $r_0$, $L$ from Lemma~\ref{lem:uniform-structure}.
\end{lemma}

\begin{proof}
All iterates lie in $\mathcal{X}$, since $z_0\in\mathcal{X}$ and accepted trial points satisfy the constraints of~\eqref{TR-subproblem}. Fix $k$ and $s$ with $\norm{s}\leq r$, and write $\ell_J(s):=\phi_J(z_k)+\inner{\nabla\phi_J(z_k)}{s}$.

\emph{Truncation.} Let $J^*\in\mathcal{A}(z_k)$ and $J\in\mathcal{J}(z_k)\setminus\mathcal{A}_k$, so that $\phi_{J^*}(z_k)=V(z_k)$ and $\phi_J(z_k)>V(z_k)+\varepsilon_V$. By Lemma~\ref{lem:uniform-structure}(b),
\[
    \phi_J(z_k+s)>V(z_k)+\varepsilon_V-L\norm{s}\geq V(z_k)+L\norm{s}\geq\phi_{J^*}(z_k+s),
\]
because $2L\norm{s}\leq\varepsilon_V$. The same chain holds with $\ell_J$, $\ell_{J^*}$ in place of $\phi_J$, $\phi_{J^*}$. Since $J^*\in\mathcal{A}_k$, Lemma~\ref{lem:uniform-structure}(a) and~\eqref{VF-approximation} give
\[
    V(z_k+s)=\min_{J\in\mathcal{A}_k}\phi_J(z_k+s),\qquad
    \widetilde V_k(z_k+s)=\min_{J\in\mathcal{A}_k}\ell_J(s).
\]

\emph{Piece errors.} For $J\in\mathcal{A}_k$, the mean value theorem and Lemma~\ref{lem:uniform-structure}(b) give
\[
    \bigl|\phi_J(z_k+s)-\ell_J(s)\bigr|
    =\Bigl|\int_0^1\inner{\nabla\phi_J(z_k+ts)-\nabla\phi_J(z_k)}{s}\,dt\Bigr|
    \leq\norm{s}\,\omega_V(\norm{s}).
\]
Since $\abs{{\displaystyle\min_J}a_J-{\displaystyle\min_J}b_J}\leq\max_J\abs{a_J-b_J}$ for finite families, $\abs{V(z_k+s)-\widetilde V_k(z_k+s)}\leq\norm{s}\,\omega_V(\norm{s})$.

\emph{Smooth part.} The function $h$ is continuously differentiable, so $\nabla h$ is uniformly continuous on the compact set $\mathcal{X}+\bar B(0,r_0)$, with a nondecreasing modulus $\omega_h$. As above, $\abs{h(z_k+s)-h(z_k)-\inner{\nabla h(z_k)}{s}}\leq\norm{s}\,\omega_h(\norm{s})$. Finally, $\tfrac12\abs{s^\top B_ks}\leq\tfrac12\beta_k\norm{s}^2\leq\tfrac12\bar\beta\norm{s}^2$ by~\ref{A4}.

Since $P_\kappa(z_k+s)-\mathcal{M}_k(z_k+s)=\bigl[h(z_k+s)-h(z_k)-\inner{\nabla h(z_k)}{s}-\tfrac12s^\top B_ks\bigr]-\kappa\bigl[V(z_k+s)-\widetilde V_k(z_k+s)\bigr]$, the estimate~\eqref{eq:model-accuracy} holds with $\omega(t):=\omega_h(t)+\kappa\,\omega_V(t)+\tfrac12\bar\beta t$.
\end{proof}

\begin{remark}\label{rem:epsV}
The radius $r$ in Lemma~\ref{lem:model-consistency} is at most $\varepsilon_V/(2L)$, so it shrinks with $\varepsilon_V$. With $\varepsilon_V=0$ and the basic choice $\mathcal{A}_k=\mathcal{A}^{0}(z_k)$, the model keeps only the optimal vertices at $z_k$. It is still first-order accurate at each fixed centre, but not uniformly as the centres approach a point where the optimal vertex changes, because the gap of an omitted piece can tend to zero. For instance, take $F=0$, $\mathcal{X}=[-1,1]\times[0,1]$, $Y(x,y)=[0,1]$ and $f_0(x,y)=x$, so that $V(x,y)=\min\{0,x\}$, and let $z_a=(-a,\tfrac12)$, $s_a=(2a,0)$ with $a\downarrow0$. The model with $\varepsilon_V=0$ keeps only the piece $x$, and $\abs{P_\kappa(z_a+s_a)-\mathcal{M}_a(z_a+s_a)}/\norm{s_a}_\infty=\kappa/2$ for every $a$. A model built on a single Clarke subgradient of $V$ is worse: at a kink it is not even pointwise first-order accurate. Neither construction gives the uniform estimate used in Step~1 of the proof of Theorem~\ref{thm:convergence}.
\end{remark}

Because the truncated family $\mathcal{A}_k$ can change abruptly when the gap $\phi_J(z_k)-V(z_k)$ crosses $\varepsilon_V$, the measure $\chi_k$ need not be a continuous function of $z_k$. For the limit argument we compare it with a measure that uses all vertex pieces. For $z\in\mathcal{X}$ and $s\in\R^{n+m}$ define
\begin{align*}
    m_z(s)&:=h(z)+\inner{\nabla h(z)}{s}-\kappa\min_{J\in\mathcal{J}(z)}\bigl(\phi_J(z)+\inner{\nabla\phi_J(z)}{s}\bigr),\\
    \chi(z)&:=P_\kappa(z)-\min\bigl\{m_z(s):\norm{s}\leq1,\ z+s\in\mathcal{X}\bigr\}.
\end{align*}

\begin{lemma}[Criticality measures]\label{lem:criticality}
Under~\ref{A1}--\ref{A3}:
\begin{enumerate}[label=\textup{(\alph*)}]
    \item $0\leq\chi(z_k)\leq\chi_k$ for every $k$;
    \item $\chi$ is lower semicontinuous on $\mathcal{X}$;
    \item for $z\in\mathcal{X}$, $\chi(z)=0$ if and only if $z$ is a stationary point of~\eqref{OPQVI-Pkappa}.
\end{enumerate}
\end{lemma}

\begin{proof}
(a) Since $\mathcal{A}_k\subseteq\mathcal{J}(z_k)$, the minimum over $\mathcal{A}_k$ is at least the minimum over $\mathcal{J}(z_k)$, so $\mathcal{M}^1_k(z_k+s)\leq m_{z_k}(s)$ for all $s$. Both measures subtract their minimum from $P_\kappa(z_k)=\mathcal{M}_k(z_k)$, which gives $\chi(z_k)\leq\chi_k$. Moreover $m_z(0)=h(z)-\kappa{\displaystyle\min_{J\in\mathcal{J}(z)}}\phi_J(z)=P_\kappa(z)$, so $s=0$ is admissible with value $P_\kappa(z)$ and $\chi(z)\geq0$.

(c) The function $m_z$ is convex, and the pieces that attain the minimum at $s=0$ are those with $J\in\mathcal{A}(z)$. The argument given after~\eqref{eq:criticality} therefore applies with $\mathcal{J}(z)$ in place of $\mathcal{A}_k$.

(b) Let $z^j\to z^*$ in $\mathcal{X}$. The admissible set of the problem defining $\chi(z^*)$ is compact and $m_{z^*}$ is continuous, so the minimum is attained at some $s^*$. By Lemma~\ref{lem:uniform-structure}(c), $\mathcal{J}(z^j)=\mathcal{J}(z^*)$ for all large $j$. On a neighbourhood of $z^*$, the functions $\phi_J$ and $\nabla\phi_J$, $J\in\mathcal{J}(z^*)$, and $\nabla h$ are continuous, and $P_\kappa$ is continuous by Lemma~\ref{lem:uniform-structure}(a). Hence $(z,s)\mapsto m_z(s)$ is continuous at $(z^*,s^*)$ along $z\in\{z^j\}$. Put $u^*:=z^*+s^*\in\mathcal{X}$ and $u^j:=z^j+\lambda_j(u^*-z^j)$, where $\lambda_j:=\min\{1,1/\norm{u^*-z^j}\}$ (and $\lambda_j:=1$ if $u^*=z^j$). By convexity of $\mathcal{X}$, $u^j\in\mathcal{X}$, and $\norm{u^j-z^j}\leq1$. Since $\norm{u^*-z^j}\to\norm{s^*}\leq1$, we have $\lambda_j\to1$, and $s^j:=u^j-z^j\to s^*$. Therefore
\[
    \liminf_{j\to\infty}\chi(z^j)\geq\lim_{j\to\infty}\bigl(P_\kappa(z^j)-m_{z^j}(s^j)\bigr)=P_\kappa(z^*)-m_{z^*}(s^*)=\chi(z^*).
\]
\end{proof}

The convergence theorem concerns the idealized version of Algorithm~\ref{alg:TR-bilevel} in which SC1 is used with $\varepsilon_1=0$ and SC2 to SC5 are switched off ($k_{\max}=\infty$). This version stops only when $\chi_k=0$. If $\chi_k>0$, then~\eqref{eq:Cauchy-constrained} gives $\pred_k>0$, so $\rho_k$ is well defined.

\begin{theorem}\label{thm:convergence}
Let Assumption~\ref{ass:standing} hold, and let Algorithm~\ref{alg:TR-bilevel} be run with $\varepsilon_1=0$ and without SC2 to SC5. Then $\{P_\kappa(z_k)\}$ is nonincreasing, and one of the following holds.
\begin{enumerate}[label=\textup{(\roman*)}]
    \item The algorithm stops at some $z_k$, and $z_k$ is a stationary point of~\eqref{OPQVI-Pkappa}.
    \item The algorithm generates an infinite sequence with
    \begin{equation}\label{eq:convergence}
        \liminf_{k\to\infty}\chi_k=0,
    \end{equation}
    and, for every subsequence $\{z_k\}_{k\in K}$ with $\chi_k\to0$ along $K$, every accumulation point of $\{z_k\}_{k\in K}$ is a stationary point of~\eqref{OPQVI-Pkappa}. In particular, $\{z_k\}$ has at least one stationary accumulation point.
\end{enumerate}
\end{theorem}

\begin{proof}
On an accepted iteration, $P_\kappa(z_{k+1})=P_\kappa(z_k)-\ared_k\leq P_\kappa(z_k)-\nu_1\pred_k$; on a rejected one, $z_{k+1}=z_k$. Hence $\{P_\kappa(z_k)\}$ is nonincreasing. On a rejected iteration we also have $\mathcal{A}_{k+1}=\mathcal{A}_k$, and $\chi_k$ does not depend on $B_k$, so $\chi_{k+1}=\chi_k$.

\emph{Case (i).} If the algorithm stops, then $\chi_k=0$, so $\chi(z_k)=0$ by Lemma~\ref{lem:criticality}(a), and $z_k$ is stationary by Lemma~\ref{lem:criticality}(c).

\emph{Step 1: small radii give successful steps.} Let $r$ and $\omega$ be as in Lemma~\ref{lem:model-consistency}. For $\varepsilon>0$ choose $t_\varepsilon\in(0,r]$ with $\omega(t)\leq(1-\nu_2)\kappa_{\mathrm{fcd}}\varepsilon$ for $t\leq t_\varepsilon$, and set
\[
    \delta(\varepsilon):=\min\Bigl\{1,\ \frac{\varepsilon}{\max\{\bar\beta,1\}},\ t_\varepsilon\Bigr\}.
\]
Suppose that $\chi_k\geq\varepsilon$ and $\Delta_k\leq\delta(\varepsilon)$. Since $\Delta_k\leq1$ and $\Delta_k\leq\chi_k/\max\{\beta_k,1\}$, condition~\eqref{eq:Cauchy-constrained} gives $\pred_k\geq\kappa_{\mathrm{fcd}}\,\varepsilon\,\Delta_k$. Because $\mathcal{M}_k(z_k)=P_\kappa(z_k)$, we have $\ared_k-\pred_k=\mathcal{M}_k(\bar z_k)-P_\kappa(\bar z_k)$, and $\norm{s_k}\leq\Delta_k\leq r$. Lemma~\ref{lem:model-consistency} then yields
\[
    \abs{\rho_k-1}=\frac{\abs{\ared_k-\pred_k}}{\pred_k}\leq\frac{\Delta_k\,\omega(\Delta_k)}{\kappa_{\mathrm{fcd}}\,\varepsilon\,\Delta_k}\leq1-\nu_2 .
\]
Thus $\rho_k\geq\nu_2\geq\nu_1$, the step is accepted, and $\Delta_{k+1}\geq\Delta_k$ by~\eqref{eq:radius-update}, because $\Delta_k\leq\Delta_{\max}$ for all $k$ (by induction from $\Delta_0\leq\Delta_{\max}$).

\emph{Step 2: proof of~\eqref{eq:convergence}.} Suppose that there are $\varepsilon>0$ and $k_0$ with $\chi_k\geq\varepsilon$ for all $k\geq k_0$. By Step~1, the radius can decrease at an iteration $k\geq k_0$ only if $\Delta_k>\delta(\varepsilon)$, and then $\Delta_{k+1}=\sigma_1\Delta_k>\sigma_1\delta(\varepsilon)$. By induction, $\Delta_k\geq\hat\Delta:=\min\{\Delta_{k_0},\sigma_1\delta(\varepsilon)\}$ for all $k\geq k_0$. If only finitely many iterations were accepted, then $\Delta_{k+1}=\sigma_1\Delta_k$ for all large $k$, and $\Delta_k\to0$, which is impossible. Hence infinitely many iterations are accepted, and on each accepted iteration $k\geq k_0$,
\[
    P_\kappa(z_k)-P_\kappa(z_{k+1})\geq\nu_1\pred_k\geq\nu_1\kappa_{\mathrm{fcd}}\,\varepsilon\min\Bigl\{\hat\Delta,\,1,\,\frac{\varepsilon}{\max\{\bar\beta,1\}}\Bigr\}>0.
\]
Therefore $P_\kappa(z_k)\to-\infty$. This contradicts the fact that $P_\kappa$ is continuous (Lemma~\ref{lem:uniform-structure}(a)) and hence bounded below on the compact set $\mathcal{X}$, which contains all iterates. This proves~\eqref{eq:convergence}.

\emph{Step 3: stationary limits.} Let $\chi_k\to0$ along $K$ and let $z^*$ be the limit of a further subsequence $\{z_k\}_{k\in K'}$; then $z^*\in\mathcal{X}$ because $\mathcal{X}$ is closed. By Lemma~\ref{lem:criticality}(a) and~(b),
\[
    0\leq\chi(z^*)\leq\liminf_{k\in K'}\chi(z_k)\leq\lim_{k\in K'}\chi_k=0,
\]
and $z^*$ is stationary by Lemma~\ref{lem:criticality}(c). Such a subsequence exists by~\eqref{eq:convergence} and the compactness of $\mathcal{X}$.
\end{proof}

\begin{remark}\label{rem:convergence-scope}
The scope of Theorem~\ref{thm:convergence} is limited in the following respects.
\begin{enumerate}[label=\textup{(\alph*)}]
    \item \emph{All accumulation points.} Theorem~\ref{thm:convergence} is a $\liminf$ result. Its proof gives stationarity of accumulation points along subsequences on which $\chi_k\to0$. It does not show that every accumulation point is stationary, nor that the whole sequence converges.
    \item \emph{Practical stopping rules.} With $\varepsilon_1>0$ and SC2 to SC5 switched off, the proof of Step~2 shows that SC1 is met after finitely many iterations. A run stopped by SC2, SC3, SC4 or SC5 carries no stationarity certificate.
    \item \emph{Relation to~\eqref{OPQVI}.} Stationarity for~\eqref{OPQVI-Pkappa} is a necessary condition, not a sufficient one. Let $\bar z$ be a local solution of~\eqref{OPQVI-R} at which~\eqref{OPQVI-R} is partially calm with a constant $\bar\kappa\leq\kappa$ (Definition~\ref{def:partial-calmness}). For $z\in\mathcal{X}$ near $\bar z$, put $\theta:=V(z)-f(z)\leq0$; partial calmness gives $P_\kappa(z)\geq F(z)+\bar\kappa\abs{\theta}\geq F(\bar z)=P_\kappa(\bar z)$. Thus $\bar z$ is a local minimizer of $P_\kappa$ on the convex set $\mathcal{X}$, and therefore $0\in\Clarke P_\kappa(\bar z)+N_{\mathcal{X}}(\bar z)$~\cite{Clarke1983}. Conversely, a stationary point given by the theorem need not be a local solution of~\eqref{OPQVI-R}, and it need not even satisfy $f(z^*)=V(z^*)$. When $f(z^*)=V(z^*)$, the point $z^*$ is feasible for~\eqref{OPQVI} and satisfies the stationarity condition of~\eqref{OPQVI-R} in which $\kappa$ is the multiplier of the constraint $f-V\leq0$. The calmness constant $\bar\kappa$ is not known in advance, so the choice of $\kappa$ remains a heuristic.
\end{enumerate}
\end{remark}

\begin{remark}\label{rem:local-rate}
We do not analyse local convergence rates. The classical superlinear and quadratic results for trust-region methods assume that the objective is twice differentiable near the limit. At a point where optimal vertices of~\eqref{Auxiliary-Problem} have distinct gradients, $V$ is not differentiable, so these results do not apply, and the local behaviour of models with curvature terms at such points is left open.
\end{remark}

\section{Numerical experiments}
\label{sec:numerics}

In this section, we illustrate the behaviour of the proposed trust-region
algorithm on a simple low-dimensional optimization problem constrained
by a quasi-variational inequality. The purpose of this first example is
to validate the value function reformulation and the penalized
trust-region strategy introduced in the previous sections. We then compare the method with Murray's single-subgradient trust-region method~\cite{Murray2022} on a test set of 34 instances: the example and 33 bilevel problems whose lower level is a generalized Nash equilibrium problem (Sections~\ref{subsec:testset} to~\ref{subsec:results}).

\subsection{A first illustrative example}\label{subsec:ex1}\label{subsec:ex1-param}

We consider the bilevel optimization problem constrained by a quasi-variational inequality
\begin{equation*}
    \min_{x,y} \; F(x,y):=(x-1)^2+(y-1.5)^2
    \quad\text{subject to}\quad 0\leq x\leq 2, \quad y\in S(x),
\end{equation*}
where $S(x)$ is the solution set of the quasi-variational inequality: find $y\in Y(x,y)$ such that $\langle f_0(x,y),\xi-y\rangle \geq 0$ for all $\xi\in Y(x,y)$, with
\begin{equation*}
    f_0(x,y)=y-(x+1),
    \qquad
    Y(x,y):= \Bigl\{\xi\in\mathbb{R} \ : \ 0\leq \xi\leq 1+\tfrac12 x+\tfrac14 y \Bigr\}.
\end{equation*}
Equivalently, $g_0(x,y,\xi) = \bigl(-\xi,\ \xi-(1+\tfrac12x+\tfrac14y)\bigr)^\top\leq 0$. This is a true quasi-variational inequality, since the feasible set $Y(x,y)$ depends on the decision variable $y$.

\paragraph*{Value function and penalized problem.}
The auxiliary lower-level problem is
\begin{equation}\label{ex:auxiliary}
    \min_{\xi\in Y(x,y)}
    \; \xi f_0(x,y).
\end{equation}
With $c(x,y):=y-x-1$ and $U(x,y):=1+\frac12x+\frac14y$, it reads ${\displaystyle\min_{0\leq \xi\leq U(x,y)}} \xi c(x,y)$, so that
\begin{equation*}
    V(x,y)  =
    \begin{cases}
        0, & \text{if } c(x,y)\geq 0,\\
        U(x,y)c(x,y), & \text{if } c(x,y)<0,
    \end{cases}
    \qquad
    f(x,y) = \langle y,f_0(x,y)\rangle = y\,c(x,y).
\end{equation*}
Since $f-V\geq 0$ by definition of $V$, the value function constraint $f-V\leq 0$ is equivalent to $f=V$. The explicit constraint $g(x,y)=g_0(x,y,y)\leq 0$ reads $0\leq y\leq \frac43+\frac23x$, so the explicit feasible set of the penalized problem is the polytope
\begin{equation*}
    \mathcal X := \Bigl\{(x,y)\in\mathbb{R}^2 \ : \ 0\leq x\leq 2,\ 0\leq y\leq \tfrac43+\tfrac23x \Bigr\}.
\end{equation*}
For $\kappa>0$, the penalized problem is the minimization over $\mathcal X$ of
\begin{equation*}
    P_\kappa(x,y) = (x-1)^2+(y-1.5)^2 + \kappa\bigl(y(y-x-1)-V(x,y)\bigr).
\end{equation*}

\paragraph*{Vertex pieces of the value function.}

The lower-level problem~\eqref{ex:auxiliary} is a linear program over the interval $[0,U(x,y)]$, and $U\geq1$ on $\mathcal X$. Its two vertices $\xi=0$ and $\xi=U(x,y)$ give the pieces
\[
    \phi_0(x,y)=0,\qquad \phi_U(x,y)=U(x,y)\,c(x,y),
\]
so that $V=\min\{\phi_0,\phi_U\}$, with gradients
\[
    \nabla\phi_0(x,y)=\begin{pmatrix}0\\0\end{pmatrix},\qquad
    \nabla\phi_U(x,y)=
    \begin{pmatrix}
        \tfrac12c(x,y)-U(x,y)\\[1mm]
        \tfrac14c(x,y)+U(x,y)
    \end{pmatrix}.
\]
Both pieces are optimal on the interface $c(x,y)=0$, where $V$ is not differentiable. Assumption~\ref{ass:standing} holds: the lower-level constraints $-\xi\leq0$ and $\xi-U(x,y)\leq0$ are affine in $\xi$, they are never active together because $U>0$ near $\mathcal X$, and $\mathcal X$ is a polytope.

\paragraph*{Trust-region model.}
Write $z=(x,y)$, $z_k=(x_k,y_k)$ and $s=z-z_k$. We use the piecewise linear model with the $\ell_\infty$ trust-region norm. The set $\mathcal A_k$ contains each piece $\phi_J$, $J\in\{0,U\}$, with $\phi_J(z_k)\leq V(z_k)+\varepsilon_V$, and
\[
    \mathcal M_k(z_k+s)
    =F(z_k)+\kappa f(z_k)
     +\bigl(\nabla F(z_k)+\kappa\nabla f(z_k)\bigr)^\top s
     -\kappa\min_{J\in\mathcal A_k}\bigl(\phi_J(z_k)+\nabla\phi_J(z_k)^\top s\bigr),
\]
where
\[
    \nabla F(x,y)=\begin{pmatrix}2(x-1)\\ 2(y-1.5)\end{pmatrix},\qquad
    \nabla f(x,y)=\begin{pmatrix}-y\\ 2y-x-1\end{pmatrix}.
\]
The subproblem is the linear program~\eqref{eq:TR-epigraph} with $B_k=0$, and $\chi_k$ is obtained from the same linear program with $\Delta_k$ replaced by $1$. Since the subproblem is solved exactly, condition~\eqref{eq:Cauchy-constrained} holds with $\kappa_{\mathrm{fcd}}=\tfrac12$.

\paragraph*{Numerical parameters.}

We use $\kappa=20$, $\varepsilon_V=0.1$, $\Delta_0=0.4$, $\Delta_{\max}=1$, $\nu_1=0.1$, $\nu_2=0.75$, $\sigma_1=0.5$ and $\sigma_2=2$. The iterates, the ratio $\rho_k$ and the radius are updated as in Algorithm~\ref{alg:TR-bilevel} and~\eqref{eq:radius-update}. The run stops by SC1 with $\varepsilon_1=10^{-6}$ or after $k_{\max}=200$ iterations. SC2 and SC3 are switched off, so that every run ends by SC1 or after $k_{\max}$ iterations. SC4 with $\Delta_{\min}=10^{-5}$ is recorded but does not stop the run. The linear programs are solved by HiGHS through \texttt{scipy.optimize.linprog}. We start from the four points $(0.2,0.2)$, $(1.5,0.5)$, $(0.5,1.0)$ and $(1.8,1.2)$, all in $\mathcal X$.

\paragraph*{Numerical results.}

Table~\ref{tab:numerical-example1} reports, for each starting point, the final point, the values of $F$, $f-V$ and $P_\kappa$ there, the final $\chi_k$, and the numbers of accepted and rejected steps. All four runs stop by SC1 at $(0.75,1.75)$, which is the solution of the example: there $F=0.125$ and $f=V$. In the runs from $(1.5,0.5)$ and $(1.8,1.2)$ the radius falls below $\Delta_{\min}$ (at iterations 34 and 33) while $\chi_k$ is still above $\varepsilon_1$, so stopping by SC4 would have ended these runs early.

\begin{table}[htbp]
\centering
\caption{Piecewise linear model with the $\ell_\infty$ norm and $\varepsilon_V=0.1$; SC2 and SC3 switched off, SC4 recorded only. Acc. and Rej. are the numbers of accepted and rejected steps, Iter. is their sum, and Stop is the stopping criterion. End points are rounded to six decimals; $\chi_k$ is evaluated at the unrounded end point.}
\label{tab:numerical-example1}
\footnotesize
\setlength{\tabcolsep}{4pt}
\resizebox{\textwidth}{!}{%
\begin{tabular}{cccccccccc}
\toprule
$(x_0,y_0)$ & $(x^*,y^*)$ & $F$ & $f-V$ & $P_\kappa$ & $\chi_k$ & Acc. & Rej. & Iter. & Stop\\
\midrule
$(0.20,0.20)$ & $(0.750000,1.750000)$ & $0.125000$ & $0$ & $0.125000$ & $0$ & $5$ & $4$ & $9$ & SC1\\
$(1.50,0.50)$ & $(0.750000,1.750000)$ & $0.125000$ & $3.9\times10^{-16}$ & $0.125000$ & $8.0\times10^{-8}$ & $16$ & $25$ & $41$ & SC1\\
$(0.50,1.00)$ & $(0.750000,1.750000)$ & $0.125000$ & $0$ & $0.125000$ & $0$ & $5$ & $3$ & $8$ & SC1\\
$(1.80,1.20)$ & $(0.750000,1.750000)$ & $0.125000$ & $0$ & $0.125000$ & $1.3\times10^{-7}$ & $14$ & $23$ & $37$ & SC1\\
\bottomrule
\end{tabular}}
\end{table}

\begin{remark}
This example is simple because $V$ is available in closed form. It shows the multi-piece model at work at a solution that lies on a kink of $V$. All four runs meet SC1. These observations agree with Theorem~\ref{thm:convergence}. In general, the auxiliary problem~\eqref{ex:auxiliary} must be solved numerically at each iteration.
\end{remark}

\subsection{Test set with a generalized Nash equilibrium lower level}
\label{subsec:testset}

A generalized Nash equilibrium problem (GNEP) with shared linear constraints fits the class of Section~\ref{subsec:linearization}. There are $N$ players. Player $\nu$ chooses $y^\nu$ and minimizes a cost $\theta_\nu(x,y)$ that is convex quadratic in $y^\nu$, subject to $y^\nu\geq0$ and to constraints shared with the other players and parametrized by the leader variable $x$. Let $f_0$ be the pseudo-gradient $(\nabla_{y^\nu}\theta_\nu(x,y))_{\nu=1}^N$, which is affine in $(x,y)$ here. For one shared row, as in T2 to T4, the generalized Nash equilibria are then the solutions of~\eqref{QVI} with
\[
    Y(x,y)=\prod_{\nu=1}^N\Bigl\{\xi^\nu\geq0:\ a_\nu^\top\xi^\nu\leq c(x)-\sum_{\mu\neq\nu}a_\mu^\top y^\mu\Bigr\},
\]
so the lower-level constraints are affine in $\xi$ and $Y$ depends on $y$ (T5 has two shared rows, with one such inequality per row). Since $Y(x,y)$ is a product, $V$ is the sum of the value functions $V_\nu$ of the players, and the model term $\widetilde V_k$ is a sum of per-player minima. Our implementation keeps, for each player, the vertices whose value is within $\varepsilon_V$ of that player's minimum, and $\mathcal A_k$ is the product of these sets. This choice contains $\mathcal A^{\varepsilon_V}(z_k)$ and is allowed in Section~\ref{subsec:models}. It uses one epigraph variable per player in~\eqref{eq:TR-epigraph}, which is equivalent to~\eqref{eq:TR-epigraph} over the product set, and its number of constraints grows linearly in $N$. If player $\nu$ plays in the relative interior of a face of positive dimension of its polytope, several of its vertices are optimal, and $V_\nu$ has a kink there provided that the corresponding piece gradients differ. At the reference solutions of 32 of the 33 instances of T1 to T4 (the example and the 32 instances of T2 to T4), at least one player has distinct optimal vertices with different piece gradients, so the solution lies on a kink of $V$. The exception is T2a with target $(9.5,5.5)$. T5 instead exercises a degeneracy in which a player is shut out by the others.

Assumption~\ref{ass:LL-polyhedral} fails wherever the capacity left to a player is zero. In families T2 to T4, we therefore place individual caps $a_\nu^\top y^\nu\leq u_\nu$ (with $a_\nu=1$ for scalar players) in the leader constraints $G$, with $\sum_{\mu\neq\nu}u_\mu<c(x)$ on $\mathcal X$. The residual capacity of each player is then bounded away from zero on $\mathcal X$. In T2, the caps are Harker's own bounds $y_\nu\leq10$, so the equilibrium set is unchanged. In T3 and T4, they are an added restriction of the leader, calibrated from the equilibrium response at a middle tax level. For each instance of T1 to T4, a linear program certifies over all of $\mathcal X$ that every nonactive lower-level row keeps a positive slack at every vertex (at least $1.09$ for T2 to T4), which gives Assumption~\ref{ass:LL-polyhedral}. (Since $Y(z)$ is a polytope, every face of $Y(z)$ contains a vertex, and the rows active at a point of a face are active at that vertex; nondegeneracy of all vertices therefore gives LICQ at every $\xi\in Y(z)$. Positive residual capacities give $\emptyset\neq Y(z)\subseteq\Xi$ on a neighbourhood of $\mathcal X$.) The leader objectives are convex quadratic. The families are as follows.
\begin{itemize}
    \item[T1] The example of Section~\ref{subsec:ex1} (one instance).
    \item[T2] Harker's two-player game~\cite{Harker1991}, with $\theta_1=y_1^2+\tfrac83y_1y_2-34y_1$, $\theta_2=y_2^2+\tfrac54y_1y_2-24.25y_2$ and shared constraint $y_1+y_2\leq C$. For $C=15$, its equilibrium set is the isolated point $(5,9)$ together with the segment $\{(t,15-t):9\leq t\leq10\}$. In T2a, $C=15$ and the leader selects an equilibrium closest to a target, $F=\norm{y-y^{\mathrm t}}^2$, with $y^{\mathrm t}\in\{(5,9),(9.5,5.5),(7,8),(2,2)\}$. For $y^{\mathrm t}=(7,8)$ there are two local solutions, the global one $(5,9)$ and $(9,6)$. In T2b, the leader also chooses $C\in[13,17]$ and $F=(C-15)^2+\norm{y-(6,8)}^2$ (five instances in total).
    \item[T3] A Cournot game with a shared capacity $x_1$ and a per-unit tax $x_2\in[0,2]$, and with $N\in\{2,3,5,10,20\}$ players with scalar strategies. The leader minimizes minus the social welfare, plus a capacity cost, a small regularization $\tfrac{\rho}{2}\norm{x}^2$ and an emission damage $w(\sum_\nu e_\nu y_\nu)^2$, which brings the leader into conflict with the equilibrium. The data are drawn at random. There are three instances per $N$, and the instance seeds are fixed in advance by an acceptance rule described below (15 instances).
    \item[T4] A two-market version of T3, in which every player has a two-dimensional strategy in a simplex defined by a shared transport capacity, and the leader sets the capacity and one tax per market. Here $N\in\{2,3,5,10\}$, with three instances per $N$ (12 instances).
    \item[T5] The river basin pollution game of Krawczyk and Uryasev~\cite{KrawczykUryasev2000} with three players and two shared environmental constraints. We use the data listed by Kim and Ferris~\cite{KimFerris2019}, whose published variational and generalized equilibria our code reproduces. We add a tax $x\in[0,2]$ on every player's marginal cost and a leader objective of our own. Each player has two upper rows that can be active together, so Assumption~\ref{ass:LL-polyhedral} fails on part of $\mathcal X$. T5 is a test outside the theory.
\end{itemize}
For T3 and T4, an instance seed is accepted only if three criteria hold, all of them computed from the exact solution and from the data, before any method is run. First, the bilevel optimal value $F^*$ exceeds $\min_{\mathcal X}F$ by at least $5\%$ of $1+|F^*|$. Second, at the global solution at least one player has two distinct optimal vertices, so that the solution lies on a kink of $V$. Third, the certificate of Assumption~\ref{ass:LL-polyhedral} holds. The second criterion selects instances where a single subgradient is expected to have difficulties, so the success rates below refer to this selected test set. The calibration rules of T3 to T5 were fixed after exploratory runs in which the equilibrium constraint was nearly inactive for welfare-type objectives; all results below use the final rules.

The reference value $F^*$ is the global optimistic value. For T1, T2, T5 and the smaller instances of T3 and T4, it comes from an enumeration of the active patterns of all players, each pattern giving a convex quadratic program. For the larger instances of T3 and T4, it comes from a numerical best-first branch and bound over the player patterns. The routines returned the status `enumerated' or `optimal' for every instance. These are numerical reference values, not rigorous certificates of global optimality. As sanity checks, the enumeration recovers the solution $(0.75,1.75)$ of T1 and the equilibrium set of Harker's game, and $\chi\leq10^{-8}$ (with all pieces, $\kappa=1000$) at the reference solution of each of the 34 instances.

\subsection{Methods and protocol}
\label{subsec:protocol}

We run Algorithm~\ref{alg:TR-bilevel} with the piecewise linear model ($B_k=0$) for $\varepsilon_V\in\{0.1,0.01\}$, and with the parameters of Section~\ref{subsec:ex1-param} ($\Delta_0=0.4$, $\Delta_{\max}=1$, $\nu_1=0.1$, $\nu_2=0.75$, $\sigma_1=0.5$, $\sigma_2=2$, $\ell_\infty$ trust region, SC1 with $\varepsilon_1=10^{-6}$, $k_{\max}=200$). Murray's method~\cite[Algorithm~1]{Murray2022} is run with the linear model, one subgradient taken from the lower-level solution returned by the simplex method, and the parameters of~\cite[Table~3.1]{Murray2022}: $\nu_1=0.01$, $\nu_2=0.9$, $\sigma_1=0.25$, $\sigma_2=2.5$, $\Delta_0=1$ (Murray's value for lower levels that are not fully convex), $\Delta_{\min}=10^{-4}$, at most 500 iterations, at most 25 unsuccessful iterations, and Murray's stopping rules. Our implementation departs from~\cite{Murray2022} in a few details: the displacement test is measured on $z=(x,y)$, since T2a has no leader variable; the radius is updated literally as in Murray's algorithm (no $\Delta_{\max}$, and the iteration limit for unsuccessful steps counts all of them); Murray's stationarity test uses the selected subgradient with tolerance $10^{-4}$; the subgradient is kept after a rejected step; and the method returns its last iterate $z_k$ instead of $(x_k,y^*_k)$, because a lower-level solution $y^*_k$ need not solve the QVI. To separate the effect of the model from that of the parameters, we also run Algorithm~\ref{alg:TR-bilevel} with $\varepsilon_V=0$. Away from exact ties, $\mathcal A_k$ then holds one piece per player, so this is the single-subgradient model inside our algorithm. The stricter tolerance on $\chi$ in our success test does not decide the comparison: 89 to 99.8 percent of Murray's runs stop by radius collapse, with a median of $\chi$ between $0.039$ and $60$ at their end points.

Each method in the main benchmark is run from the same 20 starting points per instance and with every penalty parameter in the grid $\kappa\in\{0.5,1,2,4,8,16,20,32,64,128\}$, which is Murray's grid~\cite{Murray2022} with our default $\kappa=20$ added. The single-piece variant ($\varepsilon_V=0$) uses the same grid and starting points, with $k_{\max}=200$. The starting points are drawn in $\mathcal X$ by a hit-and-run sampler with seed $2000+i$ for the $i$th instance. A run is a \emph{success} if its end point $z$ satisfies
\[
    \chi(z)\leq10^{-6},\qquad f(z)-V(z)\leq10^{-6},\qquad \abs{F(z)-F^*}\leq10^{-4}(1+\abs{F^*}),
\]
where $\chi(z)$ is the measure defined before Lemma~\ref{lem:criticality} (all pieces of $V$, no $\varepsilon_V$ truncation), evaluated with the run's $\kappa$ at the end point of every method. A run is \emph{stationary} if only the first condition holds. Theorem~\ref{thm:convergence} concerns stationarity for a fixed $\kappa$. Success also requires feasibility for~\eqref{OPQVI} and the global value, which the theory does not promise. Following Murray~\cite{Murray2022}, we also report the result that is best over the grid: for a given start, the method succeeds if some $\kappa$ of the grid gives a success. This costs ten runs per start. The code is written in Python~3.14 with NumPy~2.4.2, SciPy~1.17.1 (whose HiGHS solver is used for all linear programs) and CVXPY~1.9.3 with Clarabel~0.11.1 (for the quadratic programs of the reference solutions). It is provided as supplementary material.

\subsection{Results}
\label{subsec:results}

Table~\ref{tab:bench-best} gives the best-over-grid success rates. With $\varepsilon_V=0.1$, our method succeeds from 83 to 100 percent of the starts, depending on the family. Murray's method does not succeed from any start. Its end point attains the global value with $f-V\leq10^{-6}$ for some $\kappa$ from 20 percent of the starts in T2 and 25 percent in T5, but none of these end points satisfies the stationarity test. For our method, every start that fails in the best-over-grid sense still reaches, for some $\kappa$, a stationary point with $f-V\leq10^{-6}$, at a higher value of $F$. In T2 these are the six starts of the target $(7,8)$ that end at the local solution $(9,6)$. In T3 and T4, the excess $(F-F^*)/(1+\abs{F^*})$ at these points lies between $0.02$ and $2.7$. Such points are stationary for~\eqref{OPQVI-Pkappa}, so they are failures of global optimization rather than of Theorem~\ref{thm:convergence}.

\begin{table}[htbp]
\centering
\small
\caption{Best-over-grid success rate (percent of starts) of each method. In parentheses: Murray's rate without the stationarity test.}
\label{tab:bench-best}
\setlength{\tabcolsep}{4pt}
\begin{tabular}{lcccc}
\toprule
family & instances $\times$ starts & ours, $\varepsilon_V=0.1$ & ours, $\varepsilon_V=0.01$ & Murray (single subgradient) \\
\midrule
T1 & 1 $\times$ 20 & 100.0 & 100.0 & 0.0 (0.0) \\
T2 & 5 $\times$ 20 & 94.0 & 94.0 & 0.0 (20.0) \\
T3 & 15 $\times$ 20 & 83.0 & 83.3 & 0.0 (0.0) \\
T4 & 12 $\times$ 20 & 87.1 & 70.4 & 0.0 (0.0) \\
T5 & 1 $\times$ 20 & 100.0 & 100.0 & 0.0 (25.0) \\
\bottomrule
\end{tabular}

\end{table}

Table~\ref{tab:ablation} isolates the model. It compares Algorithm~\ref{alg:TR-bilevel} with the single-piece model ($\varepsilon_V=0$) and with the multi-piece model ($\varepsilon_V=0.1$) on all 34 instances, with the same 20 starts, the same grid of $\kappa$ and $k_{\max}=200$, that is, 6{,}800 runs for each model. With $\varepsilon_V=0$, 92.6 percent of the runs reach $k_{\max}$ and 7.5 percent end at a stationary point. With $\varepsilon_V=0.1$, 9.4 percent of the runs reach $k_{\max}$ and 91.0 percent end at a stationary point.

At the end points of the runs that reach $k_{\max}$, the median of $\chi$ is $31$ for the single-piece model and $7.7\times10^{-6}$ for the multi-piece model. The single-piece model fails in two ways. On T1 and T2, its runs that reach $k_{\max}$ reject a median of 173 of their 200 steps, as Murray's method does before its radius collapses. On T3 and T4, these runs accept a median of 124 steps, but the median of $\chi$ at their end points is about 50.

\begin{figure}[htbp]
\centering
\includegraphics[width=0.5\textwidth]{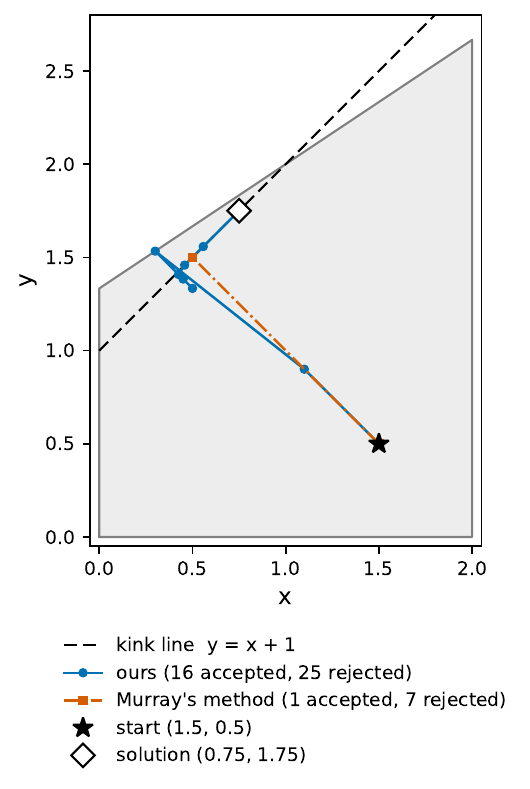}
\caption{Accepted iterates on T1 from $(1.5,0.5)$ with $\kappa=20$ for our method (blue solid line with circles, 16 accepted and 25 rejected steps) and for Murray's method (orange dash-dotted line with squares, 1 accepted and 7 rejected steps). The dashed line is the kink $y=x+1$ of $V$, the shaded region is $\mathcal X$, the star is the start and the diamond is the solution.}
\label{fig:T1-traj}
\end{figure}

The single-piece model succeeds on two instances only: T2a with target $(9.5,5.5)$, the one instance of T1 to T4 whose solution is not on a kink (88 of its 200 runs), and T5 (19 of 200 runs), which lies outside the theory. On the 32 instances of T1 to T4 whose solutions lie on a kink, it succeeds in none of the 6{,}400 runs, so its best-over-grid success rate there is zero. Of these runs, 6{,}014 reach $k_{\max}$. The 393 stationary end points violate $f\leq V$ in 351 cases, all with $\kappa\leq4$, and in the other 42 cases they are feasible with a value of $F$ above $F^*$. On the same 6{,}400 runs, the multi-piece model is stationary 5{,}790 times and succeeds 2{,}108 times, and its best-over-grid success rate is 86.3 percent. Thus, with our radius update and stopping rules and within 200 iterations, the single-subgradient model also stalls at kinks, and its failure cannot be attributed to Murray's choice of parameters alone. Figure~\ref{fig:T1-traj} shows the mechanism on T1: Murray's iterates reach the kink line $y=x+1$, where every further step is rejected, while our iterates follow the kink to the solution.

\begin{table}[htbp]
\centering
\small
\caption{Single-piece model ($\varepsilon_V=0$) against the multi-piece model ($\varepsilon_V=0.1$) in Algorithm~\ref{alg:TR-bilevel}; all instances, 20 starts and every $\kappa$ of the grid, $k_{\max}=200$. Percentages of runs that succeed (full), that are stationary and that reach $k_{\max}$; median number of rejected steps; best-over-grid success (percent of starts).}
\label{tab:ablation}
\resizebox{\textwidth}{!}{\begin{tabular}{lcccccccccc}
\toprule
family & \multicolumn{5}{c}{$\varepsilon_V=0$} & \multicolumn{5}{c}{$\varepsilon_V=0.1$} \\
\cmidrule(lr){2-6}\cmidrule(lr){7-11}
 & full (\%) & stat.\ (\%) & $k_{\max}$ (\%) & rej. & best (\%) & full (\%) & stat.\ (\%) & $k_{\max}$ (\%) & rej. & best (\%) \\
\midrule
T1 & 0.0 & 40.0 & 60.0 & 171 & 0.0 & 60.0 & 100.0 & 0.0 & 20 & 100.0 \\
T2 & 8.8 & 17.6 & 82.4 & 172 & 20.0 & 57.0 & 99.8 & 0.2 & 22 & 94.0 \\
T3 & 0.0 & 7.5 & 92.7 & 80 & 0.0 & 25.0 & 86.4 & 14.1 & 27 & 83.0 \\
T4 & 0.0 & 0.0 & 100.0 & 68 & 0.0 & 35.8 & 91.7 & 8.9 & 25 & 87.1 \\
T5 & 9.5 & 13.5 & 86.5 & 89 & 25.0 & 82.0 & 100.0 & 0.0 & 18 & 100.0 \\
\midrule
all & 1.6 & 7.5 & 92.6 & 80 & 3.7 & 36.2 & 91.0 & 9.4 & 24 & 87.1 \\
\bottomrule
\end{tabular}
}
\end{table}

Table~\ref{tab:bench-murray} describes the end points of Murray's method over all $\kappa$. Between 89 and 99.8 percent of its runs stop because the radius falls below $\Delta_{\min}$, after a median of 19 to 34 iterations, at points where $\chi$ is far from zero. The parameters $\sigma_1=0.25$ and $\Delta_{\min}=10^{-4}$ make this stop occur after a few consecutive rejections. The single-piece variant still stalls within the tested budget of 200 iterations under our radius update.

\begin{table}[htbp]
\centering
\small
\caption{Murray's method, all $\kappa$ and starts: share of runs stopped by the radius test ($\Delta_k\leq\Delta_{\min}$) and by Murray's stationarity test, and medians at the end points of the iteration count, of $\mathrm{rel}F=\abs{F-F^*}/(1+\abs{F^*})$, of $f-V$ and of $\chi$.}
\label{tab:bench-murray}
\begin{tabular}{lccccccc}
\toprule
family & radius (\%) & stationarity (\%) & other (\%) & iters & $\mathrm{rel}F$ & $f-V$ & $\chi$ \\
\midrule
T1 & 96.0 & 2.0 & 2.0 & 20 & $0.07$ & $5.8\times10^{-5}$ & $0.039$ \\
T2 & 89.3 & 0.4 & 10.3 & 21 & $0.51$ & $0.16$ & $3.1$ \\
T3 & 94.3 & 0.8 & 5.0 & 24 & $0.78$ & $6.9$ & $38$ \\
T4 & 99.8 & 0.0 & 0.2 & 34 & $1.7$ & $5.8$ & $60$ \\
T5 & 94.0 & 0.5 & 5.5 & 19 & $0.015$ & $0$ & $0.25$ \\
\bottomrule
\end{tabular}

\end{table}

Over all runs, including every $\kappa$ of the grid, our method with $\varepsilon_V=0.1$ ends at a stationary point of~\eqref{OPQVI-Pkappa} in 86 to 100 percent of the runs, depending on the family (Table~\ref{tab:bench-stationary} in the Appendix). Most of the remaining runs reach $k_{\max}$. The gap between the stationary runs and the successes comes from the penalty parameter (Table~\ref{tab:bench-kappa} in the Appendix). For small $\kappa$, some end points are approximately stationary but violate $f\leq V$. This is consistent with Remark~\ref{rem:convergence-scope}, since partial calmness establishes local exact penalization at a given local solution but does not guarantee feasibility of arbitrary stationary points of the penalized problem. For large $\kappa$, almost all end points are feasible, but more of them are stationary points with a value of $F$ above $F^*$. The best single value of $\kappa$ depends on the family: every $\kappa\geq8$ for T1 and every $\kappa\geq4$ for T5, $\kappa=8$ for T4, and $\kappa=32$ for T2 and T3. This is why we report the best result over the grid, as Murray does. An adaptive choice of $\kappa$ is not studied here.

\begin{figure}[htbp]
\centering
\includegraphics[width=0.6\textwidth]{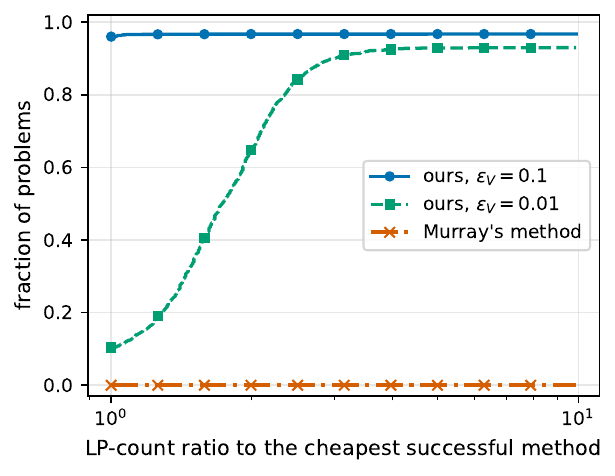}
\caption{Performance profiles of the number of LP solves on T1 to T4. The horizontal axis is the ratio of a method's solve count to the smallest count among the methods that succeed. The vertical axis is the fraction of problems solved within that ratio, where a problem is a pair (instance and start, $\kappa$) on which at least one method succeeds. The profile of Murray's method is identically zero.}
\label{fig:profile}
\end{figure}

Table~\ref{tab:bench-cost} gives the cost at $\kappa=20$. A solve is one call for a linear program (LP): step subproblems, evaluations of $\chi_k$, and the lower-level linear programs of Murray's subgradient rule. Retries after a solver failure and the final evaluation of $\chi$ at the end point are not counted. Both methods evaluate $V$ at trial points by enumerating the vertices of the players' polytopes, and our method also takes its model pieces from this enumeration; these evaluations are not counted. Murray's subgradient rule is implemented as in~\cite{Murray2022}, by one lower-level linear program per player at every new iterate, and these programs are counted. Murray's method uses fewer iterations because it stops early, but in T3 and T4 it needs more linear program solves than ours, because its subgradient rule solves one lower-level linear program per player at every new iterate. Figure~\ref{fig:profile} shows performance profiles of the solve count over all pairs (instance and start, $\kappa$) of T1 to T4 on which at least one method succeeds. Failures count as infinite cost. Murray's method succeeds on none of these problems, so its profile is identically zero. With $\varepsilon_V=0.1$, our method is the cheapest on 96 percent of these problems, and it solves 96.8 percent of them. The smaller tolerance $\varepsilon_V=0.01$ keeps fewer pieces and needs about twice as many solves (T3 and T4), and in T4 with $N=10$ it succeeds less often within 200 iterations (17 against 77 percent of the starts, best over the grid).

\begin{table}[htbp]
\centering
\small
\caption{Medians at $\kappa=20$ over all instances and starts of each family: iterations / LP solves, and accepted / rejected steps.}
\label{tab:bench-cost}
\resizebox{\textwidth}{!}{\begin{tabular}{lcccccc}
\toprule
family & \multicolumn{2}{c}{ours, $\varepsilon_V=0.1$} & \multicolumn{2}{c}{ours, $\varepsilon_V=0.01$} & \multicolumn{2}{c}{Murray} \\
\cmidrule(lr){2-3}\cmidrule(lr){4-5}\cmidrule(lr){6-7}
 & iters / solves & acc.\ / rej. & iters / solves & acc.\ / rej. & iters / solves & acc.\ / rej. \\
\midrule
T1 & 33 / 48 & 14 / 19 & 42 / 62.5 & 19 / 24 & 18 / 37 & 8.5 / 10 \\
T2 & 35 / 55 & 19 / 18.5 & 49 / 74 & 25 / 24 & 19.5 / 53 & 10 / 10 \\
T3 & 44 / 72 & 27 / 17 & 85 / 139 & 52 / 33 & 22 / 138 & 13 / 9 \\
T4 & 50 / 81.5 & 32.5 / 16 & 102.5 / 171 & 69 / 34 & 34 / 163 & 25 / 9 \\
T5 & 53 / 89.5 & 34.5 / 17 & 55.5 / 96 & 39 / 17.5 & 19 / 63 & 10 / 8 \\
\bottomrule
\end{tabular}
}
\end{table}

We reran every run of our method that reached $k_{\max}=200$ (639 runs for $\varepsilon_V=0.1$ and 1{,}146 for $\varepsilon_V=0.01$, out of 6{,}800 each) with $k_{\max}=1000$. Among these reruns, the numbers of successes were 0 and 116. Two of the latter already met the success definition at 200 iterations, so the increases were 0 and 114. For $\varepsilon_V=0.01$, the best-over-grid success rate on T4 then rises from 70.4 to 87.1 percent, and from 16.7 to 78.3 percent for $N=10$. Thus the comparison between the two tolerances depends on the iteration budget, while the comparison with the single-subgradient methods does not change. On T5, which lies outside the theory, our method with either tolerance succeeds from every start for some $\kappa$, and none of its end points on T5 lies at a tie of two upper rows. At 327 of its 400 end points some player is shut out by the others (its residual capacity is zero), and this is the degeneracy that T5 actually exercises.

\section{Conclusion}\label{sec:conclusion}

We have proposed a trust-region method for the penalized value function reformulation of an optimization problem constrained by a quasi-variational inequality. The reformulation~\eqref{OPQVI-R} requires neither convexity nor a lower-level constraint qualification, and partial calmness allows the value function constraint to be moved into the objective, which gives~\eqref{OPQVI-Pkappa}. The algorithmic part is narrower. It assumes lower-level constraints that are affine in the lower-level variable, nonempty and uniformly bounded lower-level feasible sets near $\mathcal X$, LICQ for the lower-level problem at every feasible point, and a compact convex explicit feasible set, and its models keep all nearly optimal vertex pieces of the value function.

For the idealized algorithm, Theorem~\ref{thm:convergence} gives a $\liminf$ convergence result and, when the algorithm does not stop, a stationary accumulation point of~\eqref{OPQVI-Pkappa}. Stationarity is a necessary condition only: it implies neither local optimality nor feasibility for~\eqref{OPQVI}. Local convergence rates are not analysed. On the 34-instance test set, the method with the linear model and $\varepsilon_V=0.1$ reaches the global solution, for some penalty parameter of the grid, from 83 to 100 percent of the starting points, depending on the family, while Murray's single-subgradient method with its published parameters and a single-piece variant of our method both stall at kinks of the value function within the tested iteration budgets. It would be of interest to extend the analysis to lower-level constraints that are nonlinear in the lower-level variable, and to choose the penalty parameter adaptively.

\section*{Disclosure statement}
The authors report there are no competing interests to declare.

\section*{Funding}
No funding was obtained for this research.

\section*{Declaration of generative AI use}
During the preparation of this work, the authors used Anthropic Claude (Opus 5.5) to edit the language of the manuscript, to draft and revise parts of the text, and to write and test the Python code of the numerical experiments. The authors checked all results and code, and they take full responsibility for the content of the publication.

\section*{Data availability statement}
The test instances are generated by the procedures described in Section~\ref{sec:numerics}, with the seeds stated there and listed in the supplemental material. The code that generates the instances, runs all the methods and reproduces the tables and figures, together with the result files of all runs, is provided as supplemental material with this article.

\appendix
\section{Stationarity and the penalty parameter on the test set}
\label{app:tables}

Table~\ref{tab:bench-stationary} gives, for all $\kappa$ of the grid and all starts, the share of runs that end at a stationary point, at a stationary point with $f-V\leq10^{-6}$, and at a success. Table~\ref{tab:bench-kappa} splits the runs of our method with $\varepsilon_V=0.1$ by the value of $\kappa$.

\begin{table}[htbp]
\centering
\small
\caption{All $\kappa$ and starts: percent of runs that are stationary / stationary with $f-V\leq10^{-6}$ / successes.}
\label{tab:bench-stationary}
\begin{tabular}{lccc}
\toprule
family & ours, $\varepsilon_V=0.1$ & ours, $\varepsilon_V=0.01$ & Murray \\
\midrule
T1 & 100.0 / 60.0 / 60.0 & 100.0 / 59.5 / 59.5 & 0.0 / 0.0 / 0.0 \\
T2 & 99.8 / 65.9 / 57.0 & 99.1 / 64.9 / 56.1 & 0.0 / 0.0 / 0.0 \\
T3 & 86.4 / 45.0 / 25.0 & 84.6 / 45.0 / 25.6 & 0.5 / 0.5 / 0.0 \\
T4 & 91.7 / 59.5 / 35.8 & 73.2 / 51.2 / 31.8 & 0.0 / 0.0 / 0.0 \\
T5 & 100.0 / 82.0 / 82.0 & 99.5 / 81.5 / 81.5 & 0.0 / 0.0 / 0.0 \\
\bottomrule
\end{tabular}

\end{table}

\begin{table}[htbp]
\centering
\small
\caption{Our method with $\varepsilon_V=0.1$: percent of runs per $\kappa$ that succeed, that are stationary ($\chi\le10^{-6}$) but infeasible ($f-V>10^{-6}$), and that are stationary and feasible with $\mathrm{rel}F>10^{-4}$.}
\label{tab:bench-kappa}
\begin{tabular}{l@{\hspace{6pt}}ccccc}
\toprule
& \multicolumn{5}{c}{Success (\%)} \\
\cmidrule(lr){2-6}
$\kappa$ & T1 & T2 & T3 & T4 & T5 \\
\midrule
0.5 & 0.0 & 39.0 & 0.0 & 0.0 & 0.0 \\
1 & 0.0 & 40.0 & 0.0 & 0.0 & 50.0 \\
2 & 0.0 & 40.0 & 0.0 & 0.0 & 70.0 \\
4 & 0.0 & 40.0 & 0.0 & 16.7 & 100.0 \\
8 & 100.0 & 60.0 & 5.7 & 83.3 & 100.0 \\
16 & 100.0 & 57.0 & 55.7 & 65.0 & 100.0 \\
20 & 100.0 & 77.0 & 50.0 & 58.3 & 100.0 \\
32 & 100.0 & 85.0 & 60.7 & 50.8 & 100.0 \\
64 & 100.0 & 68.0 & 45.0 & 44.2 & 100.0 \\
128 & 100.0 & 64.0 & 33.0 & 39.2 & 100.0 \\
\bottomrule
\end{tabular}
\hspace{2.5em}%
\begin{tabular}{l@{\hspace{6pt}}ccccc}
\toprule
& \multicolumn{5}{c}{Stationary, infeasible (\%)} \\
\cmidrule(lr){2-6}
$\kappa$ & T1 & T2 & T3 & T4 & T5 \\
\midrule
0.5 & 100.0 & 61.0 & 71.0 & 54.6 & 100.0 \\
1 & 100.0 & 59.0 & 67.3 & 75.4 & 50.0 \\
2 & 100.0 & 59.0 & 72.3 & 96.2 & 30.0 \\
4 & 100.0 & 60.0 & 92.3 & 78.3 & 0.0 \\
8 & 0.0 & 40.0 & 83.7 & 8.8 & 0.0 \\
16 & 0.0 & 40.0 & 15.7 & 5.0 & 0.0 \\
20 & 0.0 & 20.0 & 11.3 & 0.4 & 0.0 \\
32 & 0.0 & 0.0 & 0.0 & 1.7 & 0.0 \\
64 & 0.0 & 0.0 & 0.0 & 2.1 & 0.0 \\
128 & 0.0 & 0.0 & 0.0 & 0.0 & 0.0 \\
\bottomrule
\end{tabular}

\medskip

\begin{tabular}{l@{\hspace{6pt}}ccccc}
\toprule
& \multicolumn{5}{c}{\shortstack{Stationary, feasible,\\ $\mathrm{rel}F>10^{-4}$ (\%)}} \\
\cmidrule(lr){2-6}
$\kappa$ & T1 & T2 & T3 & T4 & T5 \\
\midrule
0.5 & 0.0 & 0.0 & 0.0 & 0.0 & 0.0 \\
1 & 0.0 & 0.0 & 0.0 & 0.0 & 0.0 \\
2 & 0.0 & 0.0 & 0.0 & 0.0 & 0.0 \\
4 & 0.0 & 0.0 & 0.0 & 0.0 & 0.0 \\
8 & 0.0 & 0.0 & 2.0 & 5.8 & 0.0 \\
16 & 0.0 & 3.0 & 17.7 & 28.3 & 0.0 \\
20 & 0.0 & 3.0 & 23.7 & 41.2 & 0.0 \\
32 & 0.0 & 15.0 & 38.7 & 47.5 & 0.0 \\
64 & 0.0 & 32.0 & 54.0 & 53.8 & 0.0 \\
128 & 0.0 & 36.0 & 64.0 & 60.4 & 0.0 \\
\bottomrule
\end{tabular}

\end{table}


\begin{thebibliography}{99}



\bibitem{ApkarianNollRavanbod2016}
P. Apkarian, D. Noll, and L. Ravanbod,
\emph{Nonsmooth bundle trust-region algorithm with applications
to robust stability}, Set-Valued Var. Anal. 24 (2016),
pp. 115--148.
doi:10.1007/s11228-015-0352-5.

\bibitem{Aus1976optim}
A. Auslender,
\emph{Optimisation: M\'ethodes Num\'eriques},
Masson, Paris, 1976.

\bibitem{Ben1988age}
J.F. Bard,
\emph{Practical Bilevel Optimization: Algorithms and
Applications}, Kluwer Academic Publishers, Dordrecht, 1998.

\bibitem{Bra1973mat}
J. Bracken and J.T. McGill,
\emph{Mathematical programs with optimization problems in the
constraints}, Oper. Res. 21(1) (1973), pp. 37--44.
doi:10.1287/opre.21.1.37.


\bibitem{calamai1987projected}
P.H. Calamai and J.J. Mor\'e,
\emph{Projected gradient methods for linearly constrained
problems}, Math. Program. 39(1) (1987), pp. 93--116.
doi:10.1007/bf02592073.

\bibitem{che1995the}
A. Chen and M. Florian,
\emph{The nonlinear bilevel programming problem: formulations,
regularity and optimality conditions}, Optimization 32(3)
(1995), pp. 193--209.
doi:10.1080/02331939508844048.

\bibitem{Clarke1983}
F.H. Clarke,
\emph{Optimization and Nonsmooth Analysis},
Wiley, New York, 1983.


\bibitem{conn2000trust}
A.R. Conn, N.I.M. Gould, and Ph.L. Toint,
\emph{Trust Region Methods},
MPS/SIAM Series on Optimization, SIAM, Philadelphia, 2000.

\bibitem{Dardour}
Z. Dardour, R. El Idrissi, E.M. Kalmoun, and L. Lafhim,
\emph{Optimality conditions for bilevel optimization with
variational inequality constraints using approximations},
Control Cybernet. 54(2) (2025), pp. 123--155.
doi:10.2478/candc-2025-0005.

\bibitem{DardourCarpathian}
Z. Dardour, R. El Idrissi, E.M. Kalmoun, and L. Lafhim,
\emph{Second-order necessary conditions for bilevel programs
via KKT reformulation}, Carpathian J. Math. 41(3) (2025),
pp. 597--618.
doi:10.37193/cjm.2025.03.01.

\bibitem{Dem2002fou}
S. Dempe,
\emph{Foundations of Bilevel Programming},
Kluwer Academic Publishers, Dordrecht, 2002.

\bibitem{dem2010sec}
S. Dempe and J. Dutta,
\emph{Is bilevel programming a special case of a mathematical
program with complementarity constraints?},
Math. Program. 131(1--2) (2012), pp. 37--48.
doi:10.1007/s10107-010-0342-1.

\bibitem{RachidJNVA}
R. El Idrissi, E.M. Kalmoun, and L. Lafhim,
\emph{Approximate KKT conditions for generalized bilevel
optimization with a variational-inequality lower level},
J. Nonlinear Var. Anal. 10 (2026), pp. 829--844.

\bibitem{RachidRairo}
R. El Idrissi, L. Lafhim, E.M. Kalmoun, and Y. Ouakrim,
\emph{Optimality conditions for bilevel optimal control
problems with non-convex quasi-variational inequalities},
RAIRO Oper. Res. 58 (2024), pp. 1789--1805.
doi:10.1051/ro/2024065.

\bibitem{FischerZemkohoZhou2022}
A. Fischer, A.B. Zemkoho, and S. Zhou,
\emph{Semismooth {N}ewton-type method for bilevel optimization:
global convergence and extensive numerical experiments},
Optim. Methods Softw. 37(5) (2022), pp. 1770--1804.
doi:10.1080/10556788.2021.1977810.

\bibitem{fletcher1982model}
R. Fletcher,
\emph{A model algorithm for composite nondifferentiable
optimization problems}, Math. Program. Stud. 17 (1982),
pp. 67--76.
doi:10.1007/bfb0120959.


\bibitem{FliegeTinZemkoho2021}
J. Fliege, A. Tin, and A. Zemkoho,
\emph{Gauss--{N}ewton-type methods for bilevel optimization},
Comput. Optim. Appl. 78(3) (2021), pp. 793--824.
doi:10.1007/s10589-020-00254-3.

\bibitem{Gfrerer2017}
H. Gfrerer,
\emph{On directional metric regularity, subregularity and
optimality conditions for nonsmooth mathematical programs},
Set-Valued Var. Anal. 21(2) (2013), pp. 151--176.
doi:10.1007/s11228-012-0220-5.

\bibitem{Gfrerer2020}
H. Gfrerer and J.V. Outrata,
\emph{On computation of limiting coderivatives of the
normal-cone mapping to inequality systems and their
applications}, Optimization 65(4) (2016), pp. 671--700.
doi:10.1080/02331934.2015.1066372.

\bibitem{Harker1991}
P.T. Harker,
\emph{Generalized Nash games and quasi-variational inequalities},
Eur. J. Oper. Res. 54 (1991), pp. 81--94.
doi:10.1016/0377-2217(91)90325-p.

\bibitem{Hua2014sev}
B. Huang and Y. Zhang,
\emph{Several results for a class of bilevel programs with
lower level variational inequality},
Optimization 63(7) (2014), pp. 1125--1144.

\bibitem{KimFerris2019}
Y. Kim and M.C. Ferris,
\emph{Solving equilibrium problems using extended mathematical
programming}, Math. Program. Comput. 11 (2019),
pp. 457--501.
doi:10.1007/s12532-019-00156-4.

\bibitem{KrawczykUryasev2000}
J.B. Krawczyk and S. Uryasev,
\emph{Relaxation algorithms to find Nash equilibria with
economic applications}, Environ. Model. Assess. 5 (2000),
pp. 63--73.
doi:10.1023/a:1019097208499.

\bibitem{levenberg1944method}
K. Levenberg,
\emph{A method for the solution of certain non-linear problems
in least squares}, Q. Appl. Math. 2(2) (1944),
pp. 164--168.
doi:10.1090/qam/10666.

\bibitem{LinXuYe2014}
G.-H. Lin, M. Xu, and J.J. Ye,
\emph{On solving simple bilevel programs with a nonconvex
lower level program}, Math. Program. 144(1--2) (2014),
pp. 277--305.
doi:10.1007/s10107-013-0633-4.

\bibitem{Liu2025}
X. Liu, M. Xu, and L. Zhang,
\emph{Second-order optimality conditions for bi-local
solutions of bilevel programs}, Optimization 74(12) (2025),
pp. 2721--2743.
doi:10.1080/02331934.2025.2468412.

\bibitem{marquardt1963algorithm}
D.W. Marquardt,
\emph{An algorithm for least-squares estimation of nonlinear
parameters}, J. Soc. Ind. Appl. Math. 11(2) (1963),
pp. 431--441.
doi:10.1137/0111030.

\bibitem{MehlitzZemkoho21}
P. Mehlitz and A.B. Zemkoho,
\emph{Sufficient optimality conditions in bilevel programming},
Math. Oper. Res. 46(4) (2021), pp. 1573--1598.
doi:10.1287/moor.2021.1122.

\bibitem{Mordukhovich2006}
B.S. Mordukhovich,
\emph{Variational Analysis and Generalized Differentiation},
Vol.~I, Grundlehren der Mathematischen Wissenschaften,
Springer, Berlin, 2006.

\bibitem{MordukhovichOutrata2007}
B.S. Mordukhovich and J.V. Outrata,
\emph{Coderivative analysis of quasi-variational inequalities
with applications to stability and optimization},
SIAM J. Optim. 18(2) (2007), pp. 389--412.
doi:10.1137/060665609.

\bibitem{more1988trust}
J.J. Mor\'e,
\emph{Trust regions and projected gradients},
in \emph{System Modelling and Optimization},
M. Iri and K. Yajima, eds.,
Lecture Notes in Control and Information Sciences Vol.~113,
Springer, Berlin, 1988, pp. 1--13.
doi:10.1007/bfb0042769.

\bibitem{more1983computing}
J.J. Mor\'e and D.C. Sorensen,
\emph{Computing a trust region step},
SIAM J. Sci. Stat. Comput. 4(3) (1983), pp. 553--572.
doi:10.1137/0904038.

\bibitem{Murray2022}
L.H. Murray,
\emph{A Trust-Region Method for Nonlinear Bilevel
Optimisation Problems with an Application in Transportation},
PhD thesis, University of Southampton, 2022.
Available at \url{https://eprints.soton.ac.uk/457380/}.

\bibitem{nocedal2006numerical}
J. Nocedal and S.J. Wright,
\emph{Numerical Optimization},
2nd ed., Springer, New York, 2006.

\bibitem{Out1994ono}
J.V. Outrata,
\emph{Necessary optimality conditions for Stackelberg
problems}, J. Optim. Theory Appl. 76(2) (1993),
pp. 305--320.
doi:10.1007/bf00939610.

\bibitem{Sta1964for}
G. Stampacchia,
\emph{Formes bilin\'eaires coercitives sur les ensembles
convexes}, C. R. Acad. Sci. Paris 258 (1964),
pp. 4413--4416.

\bibitem{steihaug1983conjugate}
T. Steihaug,
\emph{The conjugate gradient method and trust regions in
large scale optimization}, SIAM J. Numer. Anal. 20(3)
(1983), pp. 626--637.
doi:10.1137/0720042.

\bibitem{TinZemkoho2023}
A. Tin and A.B. Zemkoho,
\emph{Levenberg--{M}arquardt method and partial exact penalty
parameter selection in bilevel optimization},
Optim. Eng. 24(2) (2023), pp. 1343--1385.
doi:10.1007/s11081-022-09736-1.

\bibitem{toint1981towards}
Ph.L. Toint,
\emph{Towards an efficient sparsity exploiting {N}ewton
method for minimization},
in \emph{Sparse Matrices and Their Uses},
I.S. Duff, ed., Academic Press, London, 1981,
pp. 57--88.

\bibitem{vardi1985trust}
A. Vardi,
\emph{A trust region algorithm for equality constrained
minimization: convergence properties and implementation}, SIAM J. Numer. Anal. 22(3) (1985),
pp. 575--591.
doi:10.1137/0722035.

\bibitem{Sta1952the}
H. von Stackelberg,
\emph{The Theory of the Market Economy},
Oxford University Press, Oxford, 1952.

\bibitem{Wan2013onb}
S. Wang and X. Li,
\emph{On bilevel variational inequalities},
J. Global Optim. 56(3) (2013), pp. 1011--1027.

\bibitem{Ye1999opt}
J.J. Ye,
\emph{Optimality conditions for optimization problems with
complementarity constraints},
SIAM J. Optim. 9(2) (1999), pp. 374--387.
doi:10.1137/s1052623497321882.

\bibitem{Ye2000con}
J.J. Ye,
\emph{Constraint qualifications and necessary optimality
conditions for optimization problems with variational
inequality constraints}, SIAM J. Optim. 10(4) (2000),
pp. 943--962.
doi:10.1137/s105262349834847x.

\bibitem{ye1995optimality}
J.J. Ye and D.L. Zhu,
\emph{Optimality conditions for bilevel programming problems},
Optimization 33(1) (1995), pp. 9--27.
doi:10.1080/02331939508844060.

\bibitem{Ye1997nec}
J.J. Ye and D.L. Zhu,
\emph{A note on optimality conditions for bilevel programming problems},
Optimization 39(4) (1997), pp. 361--366.
doi:10.1080/02331939708844290.

\bibitem{Ye1997exa}
J.J. Ye and D.L. Zhu,
\emph{Exact penalization and necessary optimality conditions
for generalized bilevel programming problems},
SIAM J. Optim. 7(2) (1997), pp. 481--507.
doi:10.1137/s1052623493257344.


\bibitem{yuan1985conditions}
Y. Yuan,
\emph{Conditions for convergence of trust region algorithms
for nonsmooth optimization}, Math. Program. 31 (1985),
pp. 220--228.
doi:10.1007/bf02591750.


\end{thebibliography}
\end{document}